\documentclass[11pt]{amsart}
\usepackage{amssymb,amsmath,mathtools,booktabs,array}
\usepackage{lmodern}
\usepackage[margin=1in]{geometry}
\usepackage{graphicx}
\usepackage{tikz}
\usetikzlibrary{arrows.meta,calc}
\usepackage[hidelinks]{hyperref}
\ifdefined\pdfglyphtounicode
  \input{glyphtounicode}
\fi

\newtheorem{theorem}{Theorem}[section]
\newtheorem{proposition}[theorem]{Proposition}
\newtheorem{lemma}[theorem]{Lemma}

\newtheorem{mainthm}{Theorem}

\newtheorem{maincor}[mainthm]{Corollary}
\theoremstyle{definition}
\newtheorem{definition}[theorem]{Definition}
\newtheorem{remark}[theorem]{Remark}
\newtheorem*{remark*}{Remark}

\newcommand{\R}{\mathbb R}

\newcommand{\Lx}{\mathcal L_1}
\newcommand{\cD}{\mathcal D}
\newcommand{\cU}{\mathcal U}
\newcommand{\cS}{\mathcal S}
\DeclareMathOperator{\spec}{spec}

\newcommand{\so}{\mathfrak{so}}

\title[Rigidity of rotational self-shrinking tori]{Geometric and Spectral Rigidity of Rotational Self-Shrinking Tori}
\author{Luan Figueiredo}
\thanks{Corresponding author: Luan Figueiredo, Universidade Federal de Juiz de Fora (UFJF), Juiz de Fora, MG, Brazil; \texttt{nogardnew@gmail.com}.}
\thanks{\textbf{Acknowledgments.} The author gratefully acknowledges Professor Ezequiel Barbosa (Universidade Federal de Minas Gerais, UFMG), under whose supervision this research has been developed since 2018.}
\date{December 25, 2026}
\begin{document}
\raggedbottom
\addtolength{\abovedisplayskip}{-2pt}
\addtolength{\belowdisplayskip}{-2pt}

\begin{abstract}
We prove a spectral gap, uniform in the dimension parameter, for the meridian Jacobi operators of Angenent's self-shrinking tori. For every real $n\ge2$ and every strictly convex, reflection-symmetric closed profile in the Angenent metric, the third degree-zero Neumann eigenvalue is less than $-1/6$. The proof combines an intrinsic derivative duality with a weighted flux comparison. The gap forces every zero of the shooting map to have negative derivative. Together with an existence argument by shooting, this gives existence, uniqueness and real-analytic dependence on $n$ of the profile for all real $n\ge2$. We also obtain a lower bound for the third Neumann level of the inverse-weight operator and reduce the Gaussian Morse index and nullity to a single generalized Neumann eigenvalue. In integer dimensions we give an alternative analytical proof of rotational uniqueness and classify complete embedded self-shrinkers of revolution.
\end{abstract}
\maketitle
\section{Introduction}

Angenent \cite{An} constructed compact embedded rotational self-shrinkers $\Sigma_A^n\simeq S^1\times S^{n-1}$ for each integer $n\ge2$. Drugan--Nguyen \cite{DN} gave a variational existence proof with a weighted-length bound, while Drugan--Kleene \cite{DK} constructed infinitely many immersed rotational examples. Compactness and finiteness in rotational and reflection-symmetric classes were studied by Mramor \cite{Mramor} and Ma--Muhammad--M\o ller \cite{MMM}. The meridians are closed geodesics of the Angenent metric in the half-plane. Its weighted profile equation makes sense for every real parameter $n\ge2$. This paper develops an analytical theory of the strictly convex, reflection-symmetric profiles and their Jacobi operators. The proofs use no numerical integration.

The central result is a quantitative spectral gap that is uniform in the dimension parameter. Let $\cS_n$ be the class of such profiles (Definition~\ref{def:S}), let $\mu^{(3)}_{0,N}$ be the third Neumann eigenvalue of the rotationally invariant (degree-zero) Jacobi operator on the half-profile, and let $g(R)$ be the axial coordinate at which the arc shot horizontally from height $R$ on the symmetry axis $\{x=0\}$ becomes horizontal again, so that profiles in $\cS_n$ correspond to zeros of $g$. For every real $n\ge2$ we prove
\[
 \mu^{(3)}_{0,N}<-\frac16
 \quad\Longrightarrow\quad g'(R)<0\ \text{ at every zero of }g
 \quad\Longrightarrow\quad \#\cS_n=1 .
\]
The inequality on the left holds on every profile in $\cS_n$ and is proved without using uniqueness. Existence of a zero is proved separately by shooting (Prop.~\ref{prop:existence}). Uniqueness is thus a consequence of the spectral estimate, and the same spectral theory reduces the Gaussian Morse index and nullity to one scalar eigenvalue.

The rotational uniqueness conjecture of Kleene--M\o ller \cite{KM} was recently addressed by Duan \cite{Duan}, Perdomo--Wei \cite{PW} and Peng \cite{Peng} (respectively in $\R^3$, in all integer dimensions, and under reflection symmetry). Peng \cite[Introduction]{Peng} attributes the first proof of uniqueness in the reflection-symmetric class in all integer dimensions to Yile Liu, in an unpublished manuscript communicated to Peng on October 7, 2026; we rely on Peng's account for this attribution. Peng's earlier comparison theorems \cite{PengComp} develop the shooting approach via monotonicity of endpoint trajectories. Duan \cite[Corollary~12]{Duan} proved a strict shooting derivative and nondegeneracy of the closed meridian for $n=2$, while Perdomo--Wei \cite[Propositions~6.1 and 8.1]{PW} established strict derivative inequalities implying transversality of their matching curves in integer dimensions. Palasek \cite[Remark~7.5]{Palasek} also excluded rotationally invariant, reflection-even Jacobi fields for his rotational torus in $\R^3$ by a certified argument. We claim no priority for rotational uniqueness in integer dimensions or qualitative shooting transversality. Our proof of uniqueness is alternative and gives a quantitative analytical strengthening of the spectral conclusions.

Zihan Hans Liu \cite{LiuIndex} established index lower bounds. Berchenko-Kogan obtained analytical bounds and explicit angular eigenfunctions \cite{BKBounds} and computed the index numerically \cite{BKNum}. Our spectral estimates control every real $n\ge2$, including $2<n<3$. The degree-zero gap (Theorem~\ref{main:gap}) gives uniqueness by shooting (Theorem~\ref{main:profile}), while the angular estimates reduce the remaining index problem to one scalar threshold comparison for each degree (Theorem~\ref{thm:reduction}).
The results of this paper constitute the analytical part of the earlier combined preprint \cite{GSC}, which is version~1 of the present arXiv record. In the companion manuscript \cite{MI} these results are combined with scalar spectral comparisons to determine the Morse index and nullity of $\Sigma_A^n$ in every integer dimension and a unique degree-three spectral transition near $n_*\approx10.978$. Palasek \cite{Palasek} constructs a nonrotational embedded genus-one shrinker in $\R^3$ with local uniqueness modulo rotations; our results concern rotational profiles only.

For nonintegral $n$ we consider only the weighted profile and its one-dimensional operators.

\subsection*{Gaussian index}
A self-shrinker satisfies $H=\tfrac12\langle X,\nu\rangle$. For an oriented self-shrinker, with second fundamental form $A$ and unit normal $\nu$, put
\[
 \begin{gathered}
 d\gamma=e^{-|X|^2/4}\,d\mathrm{vol}_\Sigma,\qquad
 F(\Sigma)=(4\pi)^{-n/2}\int_\Sigma d\gamma,\\
 L=\Delta_\Sigma-\tfrac12\langle X,\nabla_\Sigma\cdot\rangle+|A|^2+\tfrac12.
 \end{gathered}
\]
The shrinker equation is the Euler--Lagrange equation of $F$ at fixed center and scale. For a normal variation of speed $v$,
\[
 \delta^2F_\Sigma(v,v)=-(4\pi)^{-n/2}\int_\Sigma vLv\,d\gamma,
 \qquad (\operatorname{ind}_F,\operatorname{nul}_F)
 =(\dim E_{>0}(L),\dim\ker L),
\]
where $E_{>0}(L)$ is the positive spectral subspace in $L^2(d\gamma)$ \cite{CM}. In particular, the index includes translations and dilations. Nondegeneracy modulo rotations means
\[
 \ker L=\{\langle JX,\nu\rangle:J\in\mathfrak{so}(n+1)\}.
\]
Write $\Sigma_A^n\simeq S^1\times S^{n-1}$ for Angenent's torus and
\[
 LH=H,\quad L\langle v,\nu\rangle=\tfrac12\langle v,\nu\rangle,\quad
 L\langle JX,\nu\rangle=0\qquad(v\in\R^{n+1},\ J\in\so(n+1))
\]
\cite{CM}.
\subsection*{The real-parameter profile}
For real $n\ge2$, set $m=n-1$ and $\mathbb H=\{(x,r):r>0\}$. For an arclength-parametrised curve $p=(x,r)$, our conventions are
\[
 T=p'=(\cos\theta,\sin\theta),\quad N=(-\sin\theta,\cos\theta),\qquad
 T'=\kappa N,\quad N'=-\kappa T.
\]
The weighted shrinking-profile equation is
\begin{equation}\label{eq:profile}
 x'=\cos\theta,\qquad r'=\sin\theta,\qquad
 \theta'=\kappa=\tfrac x2\sin\theta+D\cos\theta,\qquad D=\frac mr-\frac r2.
\end{equation}
\begin{definition}\label{def:S}
For real $n\ge2$, let $\cS_n$ consist of smooth simple closed curves in $\mathbb H$ with nowhere vanishing curvature, symmetric under $x\mapsto-x$, satisfying \eqref{eq:profile}. The curves are considered as unparametrised subsets. For integral $n$, identify each with its revolution about the centered $x$-axis, up to orthogonal transformations.
\end{definition}
On the right half-profile, take $s\in[0,b]$ from $(0,R)$ to $(0,l)$, with $b$ the half-profile arclength and $R=\max r$, $l=\min r$. Then $t=-\theta\in[0,\pi]$, $k=-\kappa>0$. Define
\[
 w=r^me^{-(x^2+r^2)/4},\quad \ell=\log w,\quad
 \mathcal A=\partial_s^2-\ell'\partial_s,\quad
 T_j=\mathcal A+1-a_j/r^2,\quad a_j=(j-1)(j+n-1).
\]
The Neumann ($v'(0)=v'(b)=0$) and Dirichlet ($v(0)=v(b)=0$) realizations of $T_j$ in $L^2(w^{-1}ds)$ have decreasing eigenvalues $\mu^{(i)}_{j,N}$ and $\mu^{(i)}_{j,D}$, respectively. Sec.~\ref{sec:setting} derives these operators from Gaussian stability for integral $n$; for real $n$ they are defined by the displayed formulas.

\begin{mainthm}[Continuous-dimensional uniqueness]\label{main:profile}
For every real $n\ge2$, the class $\cS_n$ consists of exactly one profile. In the angle parametrisation,
its initial radius and its profile depend real-analytically on $n$ (locally also across the endpoint $n=2$).
\end{mainthm}

For a profile in $\cS_n$, let $\Lambda_1$ be the principal generalized Neumann eigenvalue of $(\mathcal A+1)v=\Lambda r^{-2}v$. Its Rayleigh characterization is
\begin{equation}\label{eq:lambda}
 \Lambda_1=\sup_{v\in H^1(0,b)\setminus\{0\}}\frac{\int_0^b w^{-1}(v^2-v'^2)\,ds}{\int_0^b r^{-2}w^{-1}v^2\,ds}\le R^2.
\end{equation}
The universal bound in \eqref{eq:lambda} follows from $r\le R$.
\subsection*{Spectral rigidity, angular reduction and geometric consequences}
The next theorem contains the central estimate of the paper. Its bounds hold on every profile in $\cS_n$, without using uniqueness, and the uniqueness in Theorem~\ref{main:profile} is deduced from it.
\begin{mainthm}[Spectral rigidity]\label{main:gap}
For every real $n\ge2$ and every profile in $\cS_n$,
\[
 \mu^{(1)}_{0,N}>1=\mu^{(2)}_{0,N}>0>\mu^{(3)}_{0,N},\qquad
 \mu^{(2)}_{0,D}<-\frac14,
\]
\[
 \mu^{(2)}_{2,N}\le-\frac1{2n},
\]
and the degree-zero Neumann gap is uniform:
\[
 \mu^{(3)}_{0,N}<-\frac16\qquad(n\ge2).
\]
In particular the degree-zero Neumann kernel is trivial throughout the family.
\end{mainthm}

\begin{mainthm}[Universal angular reduction]\label{thm:reduction}
Let $n\ge2$ be integral and let $\Sigma$ be generated by a profile in $\cS_n$. Let $\Lambda_1$ be the largest Neumann eigenvalue of $(\mathcal A+1)v=\Lambda r^{-2}v$, and set $a_j=(j-1)(j+n-1)$, $d_j=\binom{n+j-1}{j}-\binom{n+j-3}{j-2}$ for $j\ge2$. Then
\[
 \operatorname{ind}_F\Sigma=3+2n+\sum_{\substack{j\ge2\\a_j<\Lambda_1}}d_j,\qquad
 \operatorname{nul}_F\Sigma=n+\sum_{\substack{j\ge2\\a_j=\Lambda_1}}d_j.
\]
In particular, if no threshold equals $\Lambda_1$, the kernel consists precisely of the normal components of ambient rotations.
\end{mainthm}

\begin{mainthm}[Geometric rigidity in integer dimensions]\label{main:geometry}
Let $n\ge2$ be an integer, and let $\Sigma^n\subset\R^{n+1}$ be a compact embedded self-shrinker diffeomorphic
to $S^1\times S^{n-1}$ and invariant under rotations about a line. The axis passes through $0$, its profile is
strictly convex, and it is symmetric across the hyperplane through $0$ perpendicular to the axis.
\end{mainthm}

\begin{mainthm}[Rotational uniqueness (alternative proof)]\label{main:rotational}
For every integer $n\ge2$, every compact embedded rotational self-shrinker in $\R^{n+1}$ diffeomorphic to
$S^1\times S^{n-1}$ is Angenent's torus, up to an orthogonal transformation.
\end{mainthm}

\begin{maincor}[Classification]\label{main:classification}
Every complete embedded self-shrinking hypersurface of revolution about an axis through $0$ in $\R^{n+1}$,
$n\ge2$ integral, is a hyperplane, the round cylinder of radius $\sqrt{2(n-1)}$, the round sphere of radius
$\sqrt{2n}$, or Angenent's torus, up to orthogonal transformation.
\end{maincor}

\begin{maincor}[Shooting zeros]\label{main:shooting}
For real $n\ge2$, shoot from $(x,r,\theta)=(0,R,0)$ using $t=-\theta$. Let $\cU$ consist of radii $R>0$ for which the solution reaches $t=\pi$ with $r,k>0$ throughout, and set $g(R)=x(\pi;R)$. Then $g$ has exactly one zero in $\cU$. For integer $n$, it is Angenent's top radius.
\end{maincor}
\subsection*{Organization of the paper}
We set up the operators and shooting map in Section~2 and prove existence in Section~3. Section~4 establishes the spectral gaps and angular reduction; it opens with an outline of the argument and a table of its local notation. Section~5 proves uniqueness and classification using Appendix~\ref{app:F1}, \cite[Proposition~2(2)]{KM} and comparisons adapted from \cite{PW,Duan}.

\section{Geometric and spectral preliminaries}\label{sec:setting}
\subsection{Rotational geometry and the Angenent metric}
For integer $n\ge2$ and an arclength-parametrised profile $p=(x,r)$ in $\mathbb H$, define
\[
 \Phi(s,\omega)=(x(s),r(s)\omega),\quad \omega\in S^{n-1},\qquad
 g_\Sigma=ds^2+r^2g_{S^{n-1}},\quad d\gamma=w\,ds\,d\omega.
\]
For every real $m\ge1$, the weighted length is the length for the conformal metric
\[
 \mathcal L_m(\Gamma)=\int_\Gamma w\,ds,
 \qquad g_m=w^2(dx^2+dr^2).
\]
When $m+1=n$ is an integer, $F(\Sigma_\Gamma)=|S^{n-1}|(4\pi)^{-n/2}\mathcal L_m(\Gamma)$. A normal variation of the profile with speed $v$ gives
\[
 \delta\mathcal L_m(v)=\int_\Gamma w(\langle\nabla\log w,N\rangle-\kappa)v\,ds.
\]
Thus $\delta\mathcal L_m=0$ if and only if $\kappa=\langle\nabla\log w,N\rangle$, i.e.\ \eqref{eq:profile}. For integral $n=m+1$ this is equivalent to the shrinker equation, since arbitrary profile normal speeds test the rotationally invariant shrinker defect.

\subsection{Angular decomposition and operator domains}
In integral dimensions let
\[
 \mathcal H_j=\ker(-\Delta_{S^{n-1}}-j(j+n-2)),\quad d_j=\dim\mathcal H_j,
 \qquad d_0=1,\ d_1=n,
\]
with $d_j=\binom{n+j-1}{j}-\binom{n+j-3}{j-2}$ for $j\ge2$. The weighted metric yields
\[
 L^2(\Sigma,d\gamma)\cong\widehat{\bigoplus}_{j\ge0}L^2(\Gamma,w\,ds)\otimes\mathcal H_j,
 \qquad L=\bigoplus_{j\ge0}L_j\otimes I_{\mathcal H_j}.
\]
Here the separated operators (also defined for real $n$) are
\[
 L_j=\partial_s^2+\ell'\partial_s+V_j,
 \qquad V_j=\kappa^2+\frac{m\cos^2\theta}{r^2}+\frac12-\frac{j(j+n-2)}{r^2}.
\]
Indeed, the principal curvature squares sum to $\kappa^2+m\cos^2\theta/r^2$, and the weighted Laplacian in the meridian variable is $w^{-1}\partial_s(w\partial_s)$. Differentiating along \eqref{eq:profile},
\begin{align*}
 \ell'&=m\sin\theta/r-\tfrac12(x\cos\theta+r\sin\theta),\\
 \ell''&=m\kappa\cos\theta/r-m\sin^2\theta/r^2-\tfrac12
       +\tfrac\kappa2(x\sin\theta-r\cos\theta)\\
 &=\kappa^2-m\sin^2\theta/r^2-\tfrac12.
\end{align*}
The unitary map $f\mapsto v=wf$ from $L^2(w\,ds)$ to $L^2(w^{-1}ds)$ gives
\[
 wL_jw^{-1}=\partial_s^2-\ell'\partial_s+V_j-\ell''
 =\mathcal A+1-a_j/r^2=T_j.
\]
For every real $m\ge1$, the linearization of the weighted geodesic defect
$\kappa-\langle\nabla\log w,N\rangle$ in the normal direction $fN$ is
\begin{equation}\label{eq:normal-linearization}
 f''+\ell'f'+(\kappa^2-\operatorname{Hess}(\log w)(N,N))f=L_0f.
\end{equation}
Indeed, the normal variations of curvature and normal vector are
$\delta\kappa=f''+\kappa^2f$ and $\delta N=-f'T$; also
$\operatorname{Hess}(\log w)(N,N)=-1/2-m\cos^2\theta/r^2$.
A tangential variation differentiates the defect along the curve and contributes zero on a solution.
For $n=2$, the conjugated expression agrees with the angular operator of Berchenko-Kogan \cite[Theorem~3.7]{BKBounds}, with the conformal factor proportional to $w$ and the sign of the stability operator interpreted in the present convention. We record the spherical-harmonic form in general integer dimensions and the real-parameter one-dimensional extension. For symmetric profiles, reflection gives the even and odd half-problems. On $[0,b]$ put
\[
 \mathcal D_N=\{v\in H^2(0,b):v'(0)=v'(b)=0\},\qquad
 \mathcal D_D=\{v\in H^2(0,b):v(0)=v(b)=0\}.
\]
Since $\ell'(0)=\ell'(b)=0$, conjugation preserves both boundary conditions. These are regular self-adjoint Sturm--Liouville problems; for $B=N,D$,
\[
 \mu^{(1)}_{j,B}>\mu^{(2)}_{j,B}>\cdots\longrightarrow-\infty,
 \qquad \#\{\text{interior zeros of the $i$th eigenfunction}\}=i-1
\]
\cite[Chapter~8]{CL}. For real $n$, these half-problems are defined without spherical harmonics. The generalized Neumann spectrum is
\[
 (\mathcal A+1)v=\Lambda r^{-2}v,\quad v\in\mathcal D_N,\qquad
 \Lambda_1>\Lambda_2>\cdots\longrightarrow-\infty,
\]
self-adjoint as $\mathcal J=r^2(\mathcal A+1)$ in $L^2(r^{-2}w^{-1}ds)$. The Rayleigh formula is \eqref{eq:lambda}.

\subsection{The shooting problem and angle parametrisation}
For the initial data $(x,r,\theta)(0)=(0,R,0)$, set $t=-\theta$. The angle system is
\[
 k=-\kappa=\tfrac x2\sin t-D\cos t,\qquad
 (x_t,r_t)=k^{-1}(\cos t,-\sin t).
\]
Here primes denote arclength derivatives and subscripts $t$ angle derivatives. The right-half tangent and normal are $T=(\cos t,-\sin t)$ and $N=(\sin t,\cos t)$. Define the shooting domain and function by
\[
 \cU=\{R>0:\text{the solution exists on }[0,\pi]\text{ with }r,k>0\},
 \qquad g:\cU\to\R,\quad g(R)=x(\pi;R).
\]
By ODE dependence on the compact interval, $\cU$ is open and $g\in C^\infty(\cU)$. For $R\in\cU$,
\[
 g(R)=0\ \Longrightarrow\ x(0)=x(\pi)=0,\quad
 \operatorname{sgn}x_t=\operatorname{sgn}\cos t
 \ \Longrightarrow\ x|_{(0,\pi)}>0,\qquad r_t<0.
\]
Horizontal endpoint tangents, reflection invariance of \eqref{eq:profile} and ODE uniqueness give smooth closure. Strict radial monotonicity gives simplicity; $k>0$ and total absolute turning $2\pi$ give $\gamma\in\cS_n$, with $l=r(\pi)>0$.
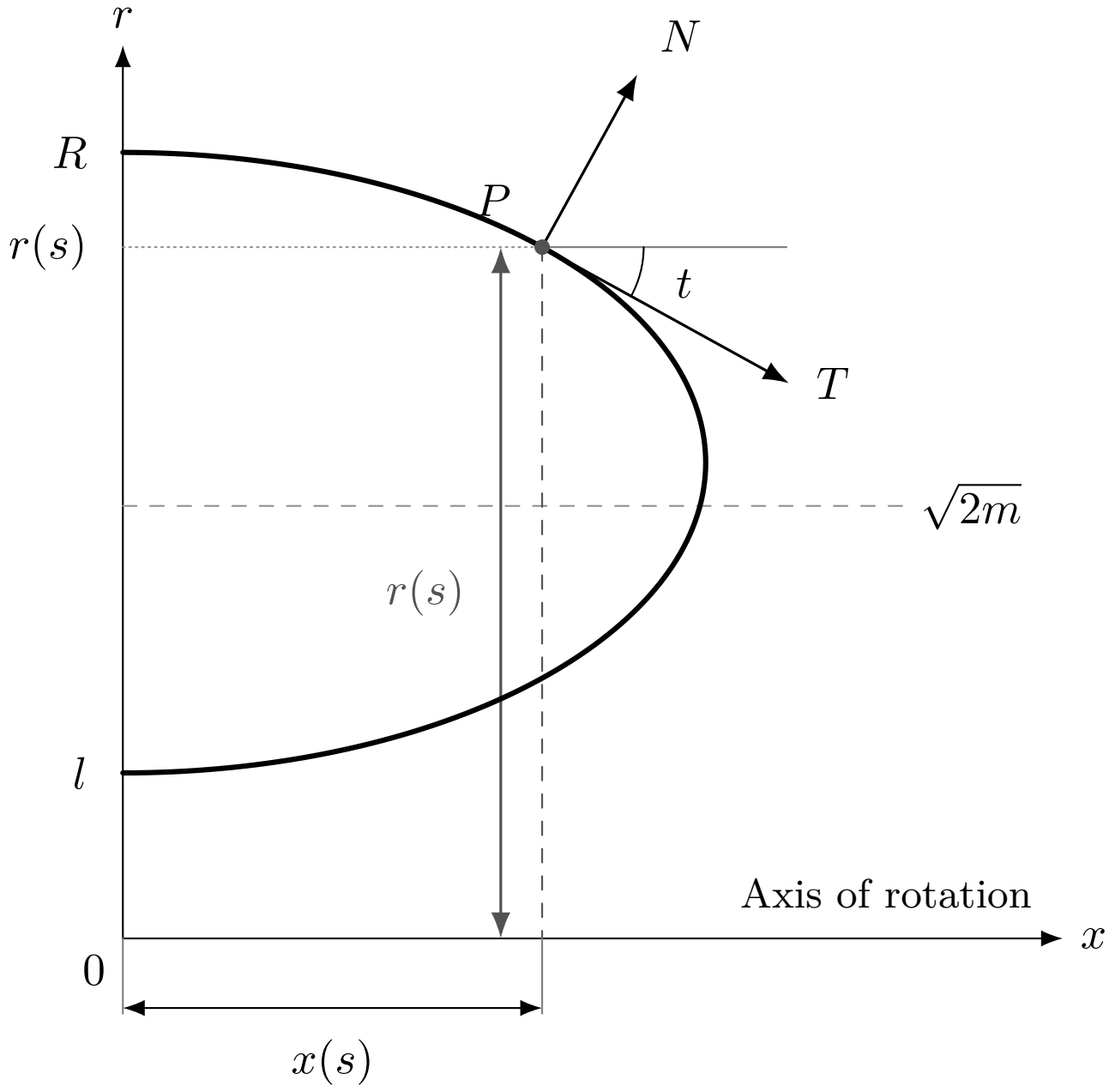
\begin{figure}[htbp]
\centering
\begin{tikzpicture}[x=1.45cm,y=1.45cm,>=Latex,font=\small,line cap=round,line join=round]
  \definecolor{radiusblue}{gray}{0.32}
  \pgfmathsetmacro{\px}{3.10*sin(46)}
  \pgfmathsetmacro{\py}{2.53+1.65*cos(46)}
  \pgfmathsetmacro{\ang}{atan(1.65*sin(46)/(3.10*cos(46)))}
  \coordinate (P) at (\px,\py);
  % The meridian is a schematic ellipse, with P computed on it.
  \draw[->] (0,0) -- (0,4.75) node[above] {$r$};
  \draw[->] (0,0) -- (5.0,0) node[right] {$x$};
  \node[below left] at (0,0) {$0$};
  \node[left=4pt] at (0,4.18) {$R$};
  \node[left=4pt] at (0,.88) {$l$};
  \draw[gray!85,dashed] (0,2.30) -- (4.15,2.30) node[right,black] {$\sqrt{2m}$};
  \draw[gray!85,densely dotted] (0,\py) -- (P);
  \node[left=4pt] at (0,\py) {$r(s)$};
  \draw[radiusblue,dashed] (P) -- (\px,0);
  \draw[radiusblue,<->,semithick] ({\px-.22},0) -- ({\px-.22},\py) node[midway,left=4pt] {$r(s)$};
  \draw[line width=1.15pt] plot[domain=0:180,samples=151,variable=\a] ({3.10*sin(\a)},{2.53+1.65*cos(\a)});
  \draw[gray,thin] (P) -- ++(1.30,0);
  \draw[->,semithick] (P) -- ++(-\ang:1.50) node[right=2pt] {$T$};
  \draw[->,semithick] (P) -- ++({90-\ang}:1.05) node[above right=1pt] {$N$};
  \draw[thin] ($(P)+(.54,0)$) arc[start angle=0,end angle=-\ang,radius=.783cm];
  \node at ($(P)+({.78*cos(-\ang/2)},{.78*sin(-\ang/2)})$) {$t$};
  \fill[radiusblue] (P) circle (1.7pt);
  \node[above left=3pt] at (P) {$P$};
  \draw[gray,thin] (\px,0) -- (\px,-.40);
  \draw[gray,thin] (0,0) -- (0,-.40);
  \draw[<->] (0,-.37) -- (\px,-.37) node[midway,below=3pt] {$x(s)$};
  \node[above=3pt,anchor=south east,font=\footnotesize] at (4.93,0) {Axis of rotation};
\end{tikzpicture}
\caption{Schematic right half of the convex shrinking profile (not to scale). At $P=(x(s),r(s))$, the radius $r(s)$ is the distance to the axis of rotation. Arclength $s$ increases from $(0,R)$ to $(0,l)$, with $T=(\cos t,-\sin t)$ and $N=(\sin t,\cos t)$. The horizontal dashed reference marks the cylindrical radius $\sqrt{2m}$.}
\label{fig:profile}
\end{figure}

\subsection{The degree-zero Neumann problem}
On the half-profile $[0,b]$ in arclength, the conjugated degree-zero operator is
\[
  T_0v=v''-\ell'v'+P_0v,\qquad P_0=1+\frac m{r^2}=\frac1h,\qquad h:=\frac{r^2}{r^2+m},
\]
self-adjoint in $L^2(w^{-1}ds)$ and unitarily equivalent to $L_0$ (App.~\ref{app:F1}). The Neumann problem
$(0,N)$ imposes $v'(0)=v'(b)=0$. On profiles in $\cS_n$, $\mu^{(1)}_{0,N}>1=\mu^{(2)}_{0,N}$, with eigenfunction
$wH$ for the conjugated eigenvalue $1$ (Lem.~\ref{lem:H}).

\begin{proposition}[Shooting transversality; App.~\ref{app:F1}]\label{prop:crossing}
Let $R_0\in\cU$ with $g(R_0)=0$. If $\mu^{(3)}_{0,N}<0$ on the corresponding profile, then $g'(R_0)<0$. If
$I\subseteq\cU$ is an interval and $\mu^{(3)}_{0,N}<0$ at every zero of $g$ in $I$, then $g$ has at most one
zero in $I$.
\end{proposition}

\section{Geometric estimates and the global shooting problem}
\subsection{Geometry of the class \texorpdfstring{$\cS_n$}{S}}\label{sec:geometry}

We adapt the comparisons of \cite[Lemmas~2.2--2.4]{PW} to $\cS_n$. The same graph identity controls both the radial distance on a closed profile and the first quadrant of the shooting arc. Put
\[
  y=\frac{x^2}2,\qquad \chi=\frac{xk}{\sin t}\quad(0<t<\pi).
\]

\begin{proposition}\label{prop:geometry}
Let $\Sigma\in\cS_n$, with top radius $R$, i.e.\ the profile meets $\{x=0\}$ at $(0,R)$ and $(0,l)$, $R>l$.
Then:
\begin{enumerate}
\item $R>\sqrt{2n}$;
\item $0<\chi<1$ on the open half-profile;
\item $y<1$ on the half-profile; in fact the half-width $x_{\max}=\max x$ satisfies $x_{\max}<\sqrt2$.
\end{enumerate}
\end{proposition}

\begin{proof}
On the upper axial graph $r=\phi(x)$ put $F=\phi^2-x\phi\phi'$. The graph equation gives
\begin{equation}\label{eq:axial-sign}
 2\phi\phi''=(1+\phi'^2)(2m-F),\qquad
 (EF')'=Ex\phi'\phi''(F-2n),\quad
 E=\exp\left(-\int_0^x\tfrac z2(1+\phi'(z)^2)\,dz\right).
\end{equation}
The second identity follows by differentiating the first and using $F'=\phi'F/\phi-x\phi\phi''$.
On $0<x<x_{\max}$, strict convexity and symmetry give $\phi',\phi''<0$, and $F'(0)=0$.
If $F(0)<2n$, integration would keep $F$ decreasing throughout this interval, contrary to
$F\to+\infty$ at the vertical tangent. Equality would force $F\equiv2n$ by uniqueness for the linear equation for $F-2n$.
Thus $R^2=F(0)>2n$, and the same sign argument gives $F'>0$ for $x>0$.

On either axial graph $r=\phi(x)$ let $\eta=x^2+\phi^2$. On the upper graph
$\eta''=(1+\phi'^2)(2n-F)<0$, while on the lower graph $\eta''=2(1+\phi'^2+\phi\phi'')>0$
by convexity. Both graphs are even. Hence $x^2+r^2$ decreases strictly along the right half from top to bottom,
with nonzero arclength derivative also at the vertical tangent, where it equals $-2r$.
At the bottom $k=D(l)>0$, so $l^2<2m$.

Return to arclength from the top. Using $(wk)'=-mw\sin t\cos t/r^2$ and the profile equation gives
\[
 J=rw(\sin t-xk),\qquad J'=\tfrac12 w\sin^2t\,(x^2+r^2-2n).
\]
Thus $J$ first increases and then decreases, vanishing at both tips. Hence $J>0$ inside,
which gives $0<\chi<1$. At $t=\pi/2$, $k=x_{\max}/2$, so $x_{\max}^2/2<1$.
\end{proof}

\begin{proposition}[Universal width]\label{prop:width}
On every profile in $\cS_n$,
\[
 0<y=\frac{x^2}{2}<h=\frac{r^2}{r^2+m}
\]
on the open half-profile.
\end{proposition}
\begin{proof}
Regard $Y=x^2/2$ temporarily as a function of $r$. The profile equation gives $Y_{rr}+1=(1-\chi)/\sin^2t>0$. At any fixed point set
\[
 u=Y_r,\quad S=y+u^2/2,\quad c_0=r+u.
\]
Strict convexity of $2Y+r^2$ gives the supporting semicircle inequality $x(\tilde r)^2\ge 2S-(\tilde r-c_0)^2$ on $[l,R]$, strictly except at the contact point. Its half-disc is contained in the profile region: the two roots lie strictly between $l$ and $R$, since $x(l)=x(R)=0$ and $r$ lies strictly between the roots. In particular $c_0>\sqrt{2S}$.

The turning identity $\int_0^b k\,ds=\pi$, using $k\,ds=-x\,dr/2-D\,dx$, gives
\begin{equation}\label{eq:area}
 \int_l^R x(1+m/r^2)\,dr=\pi.
\end{equation}
\begin{figure}[htbp]
 \centering\includegraphics[width=0.77\linewidth]{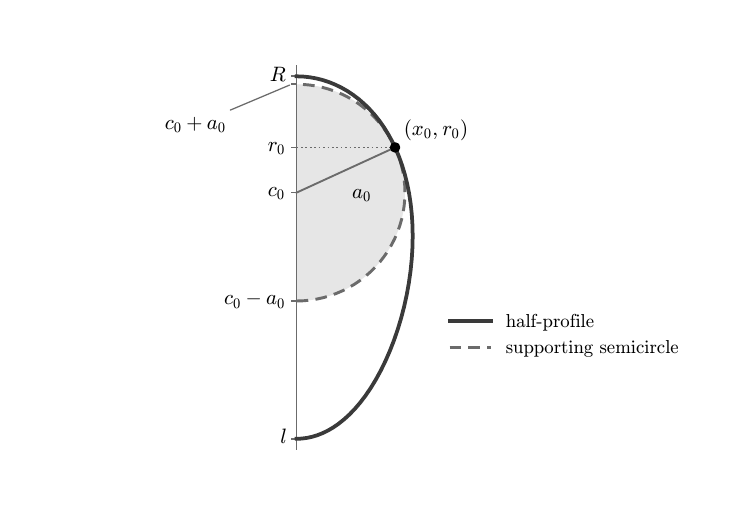}
 \caption{Supporting semicircle in the universal width proof. Numerical illustration for $n=2$.}\label{fig:semicircle}
\end{figure}
The elementary semicircle integrals
\[
 \begin{aligned}
 \int_{c-a}^{c+a}\sqrt{a^2-(r-c)^2}\,dr&=\pi a^2/2,\\
 \int_{c-a}^{c+a}r^{-2}\sqrt{a^2-(r-c)^2}\,dr&=\pi(c/\sqrt{c^2-a^2}-1)
 \end{aligned}
\]
(substitute $r=c+a\cos\varphi$ and integrate by parts in the second) imply
\begin{equation}\label{eq:semicircle}
 S+m\left(\frac{c_0}{\sqrt{c_0^2-2S}}-1\right)<1.
\end{equation}
Suppose $y\ge h$. Write $\beta=r^2/m$, $v=u/r$, $a=1/(m(1+\beta))$. Since $c_0^2-2S=r^2+2ru-2y$, equation~\eqref{eq:semicircle} implies
\[
 \frac{\beta v^2}{2}+\frac{1+v}{\sqrt{1+2v-2a}}<1+a.
\]
Also $\chi=y+Du<1$ gives $v-a<\beta v/2$. Put $z=v-a$. Since $1+2z>0$ and $1+v>0$,
\[
 \frac{1+v}{\sqrt{1+2z}}\ge\frac{1+a+z}{1+z}=1+\frac{a}{1+z}.
\]
Both cases contradict the strict upper bound $1+a$:
\[
 \begin{array}{ll}
 z\le0:&1+a/(1+z)\ge1+a,\\
 z>0:&az<\beta av/2<\beta v^2/2,\\
 &\beta v^2/2+1+a/(1+z)\ge\beta v^2/2+1+a-az>1+a.
 \end{array}
\]
\end{proof}

\begin{proposition}[Global chord asymmetry]\label{prop:asym}
For every profile in $\cS_n$, let $U(x)>L(x)$ be the upper and lower radial
graphs on $0\le x<X=x_{\max}$, with common endpoint $r_*=U(X)=L(X)$.
Set $c=\sqrt{2m}$. For $0<x<X$,
\[
 (U+L)'>0,\qquad (UL)'>0,\qquad
 \sqrt{Rl}<c<\frac{R+l}{2}<\frac{U(x)+L(x)}2<r_* .
\]
The product $UL$ crosses $c^2$ exactly once on $(0,X)$,
and the inner tip has strictly greater curvature than the outer tip.
\end{proposition}
\begin{proof}
In this proof primes denote $x$-derivatives. Set
\[
 p=-U',\quad q=L',\quad \alpha=\arctan p,\quad \beta=\arctan q,
 \qquad a=\int_0^1\frac{dz}{1+((1-z)p+zq)^2}.
\]
On $0<x<X$ both slopes are positive. By Prop.~\ref{prop:geometry},
\[
 \frac{d}{ds}(x\cot t-r)=\frac{\sin t-xk}{\sin^2t}>0 .
\]
Comparison with its value $-r_*$ at the vertical tangent gives
$U-r_*>x/p$ and $r_*-L>x/q$. Consequently the graph equations
$\alpha'=xp/2-D(U)$ and $\beta'=xq/2+D(L)$ give
\[
 \alpha'+\beta'=\tfrac x2(p+q)+(U-L)\left(\tfrac12+\frac m{UL}\right)
 >\tfrac x2(p+q+1/p+1/q).
\]

We claim $a'<-x/2$. Regard $a$ as a function of the two angles. For $p<q$,
$a=(\beta-\alpha)/(q-p)\le1/(1+pq)$ by the tangent subtraction formula. Hence
\[
 -a_\alpha=\frac{1-(1+p^2)a}{q-p}\ge\frac p{1+pq},\qquad
 -a_\beta=\frac{(1+q^2)a-1}{q-p}\ge -a_\alpha .
\]
The last inequality follows from Jensen's inequality, since
$a\ge[1+(p^2+pq+q^2)/3]^{-1}\ge 2/(2+p^2+q^2)$.
By symmetry and continuity both negative partial derivatives are at least
$\min(p,q)/(1+pq)$. Since both angles increase strictly,
\[
 -a'>\frac x2\frac{\min(p,q)}{1+pq}(p+q+1/p+1/q)
 =\frac x2\frac{p+q}{\max(p,q)}>\frac x2 .
\]

Put $h=U+L-2c$. Then $ah'=\beta-\alpha$ vanishes at $0$ and tends to zero at $X$.
Using $D(r)=-(r-c)+(r-c)^2/(2r)$ gives
\[
 \mathcal P h:=(ah')'-\tfrac x2 h'+h
 =\frac{(U-c)^2}{2U}+\frac{(L-c)^2}{2L}=:G>0,
 \qquad \mathcal P x=a'+x/2<0.
\]
Let $\rho=\exp(-\int_0^x z/(2a(z))\,dz)$. Integration of
$(\rho ah')'=\rho(G-h)$ gives $\int_0^X\rho h=\int_0^X\rho G>0$.
If $h(0)\le0$, take any component of $\{h>0\}$. On it
\[
 [\rho a(xh'-h)]'=\rho(xG-h\mathcal P x)>0 .
\]
The expression in brackets is nonnegative at the left endpoint and nonpositive
at the right. If the right endpoint is $X$, its limit is zero since $a\to0$,
$ah'\to0$ and $0<\rho\le1$. This contradiction proves $h(0)>0$.

We next show that $A=\beta-\alpha$ is positive on $(0,X)$. As $A=a(q-p)$,
the graph equations give
\[
 A'=\frac{xA}{2a}+D(U)+D(L),\qquad
 A''-\frac x2(A/a)'+\frac{m}{U^2a}A=-m(L^{-2}-U^{-2})q .
\]
Thus $B=A/x$ satisfies
\begin{equation}\tag{*}\label{eq:chordB}
 B''+\left(\frac2x-\frac{x}{2a}\right)B'
 +\frac1a\left(\frac{D(U)}U+\frac{xa'}{2a}\right)B
 =-m(L^{-2}-U^{-2})\frac qx<0 .
\end{equation}
It extends evenly and smoothly at zero and continuously with $B(X)=0$.

Suppose $B$ has a nonpositive minimum on $[0,X)$. At zero the first two
terms of \eqref{eq:chordB} tend together to $3B''(0)$, the coefficient of $B$
tends to $D(R)/R<0$, and $q/x\to D(l)>0$. This excludes a minimum there.
At an interior minimum with $B=0$ the equation immediately gives a contradiction.
At a negative interior minimum we have $p>q$ and $A'=A/x<0$. Hence
\[
 2D(U)<D(U)+D(L)=A'+\tfrac x2(p-q)<\tfrac x2 p.
\]
On the other hand the upper-graph inequality $U^2+xUp>2n$ from
Prop.~\ref{prop:geometry} gives $\alpha'>1/U$. Jensen's inequality above now yields
\[
 -\frac{a_\alpha}{a}=\frac{1+p^2-1/a}{p-q}\ge\frac{2p+q}{3},
 \qquad -\frac{a'}a>\frac{2p}{3U}.
\]
Thus $D(U)/U+xa'/(2a)<xp/(4U)-xp/(3U)<0$, again contradicting
\eqref{eq:chordB}. This proves $B>0$ on $[0,X)$.

Consequently $q>p$ gives $(U+L)'>0$ and $(UL)'=Uq-Lp>0$.
Together with $h(0)>0$ this proves the midpoint ordering. Finally,
\[
 0<B(0)=A'(0)=k_l-k_R=D(l)+D(R)
 =\frac{R+l}{2}\left(\frac{c^2}{Rl}-1\right),
\]
where $k_l,k_R$ denote the tip curvatures. Thus $Rl<c^2<r_*^2$,
and strict increase gives the unique product crossing.
\end{proof}

\subsection{The global shooting domain}\label{sec:domain}

\begin{proposition}\label{prop:domain}
For every $n\ge2$, $(\sqrt{2n},\infty)\subset\cU$.
\end{proposition}

\begin{proof}
Fix $R>\sqrt{2n}$ and follow the solution of \eqref{eq:profile} from $(0,R,0)$ with $t=-\theta$.

\emph{First quadrant.} While $0\le t<\pi/2$, the arc is a graph $r=\phi(x)$ with $\phi(0)=R$, $\phi'(0)=0$ and
\[
  \frac{\phi''}{1+\phi'^2}=\frac{x\phi'-\phi}2+\frac m\phi .
\]
For $F=\phi^2-x\phi\phi'$ we have $F(0)=R^2>2n$ and $F'(0)=0$.
As long as $F>2n$, \eqref{eq:axial-sign} gives $\phi''<0$, hence $\phi'<0$ for $x>0$ and then $F'>0$.
Thus $F>R^2$ and $k>0$ persist up to the first vertical point or the axis.

Concavity and monotonicity imply finite graph length. The only endpoints are $t=\pi/2$ with $r>0$ (then $k=x/2>0$), or $r\to0$. In the latter case, put $z=\cos t$, $W_1=r^me^{-r^2/4}$ and $X=\lim x>0$. Then
\[
 (W_1z)_r=\tfrac12W_1x\sin t,\quad
 W_1z=\tfrac12\int_0^rW_1x\sin t
 \quad\Longrightarrow\quad z=O(r),\quad t\to\pi/2.
\]
Indeed $x\sin t\to X$ and $W_1/r^m\to1$ as $r\downarrow0$, so the integral divided by $rW_1$ gives $z/r\to X/(2(m+1))$. Hence, in this hypothetical first-quadrant approach to the axis,
\[
 F=r^2+\frac{xr\sin t}{z}\longrightarrow 2(m+1)=2n<R^2,
\]
contradicting $F>R^2$. Thus the first vertical point has $r>0$; no limit of $F$ across the vertical tangent is being asserted.

\emph{Second quadrant.} Since $(wk)'=-mw\sin t\cos t/r^2\ge0$, we have
$wk\ge c>0$ from the vertical point onwards. As $w\le r^m$ and $0<r\le R$,
\[
 0<\frac{ds}{dt}=\frac1k\le\frac{r^m}{c}\le\frac{R^m}{c},\qquad
 \left|\frac{d\log r}{dt}\right|\le\frac{r^{m-1}}c\le\frac{R^{m-1}}c .
\]
Thus arclength stays finite and $r$ stays away from zero. The angle system continues through $t=\pi$.
\end{proof}

\begin{proposition}[Existence by shooting]\label{prop:existence}
For every real $m=n-1\ge1$, $g(R)>0$ for $R>\sqrt{2n}$ sufficiently close to $\sqrt{2n}$, and $g(R)<0$
for all sufficiently large $R$. In particular $\cS_n\ne\varnothing$.
\end{proposition}
\begin{proof}
Let $R_0=\sqrt{2n}$. The sphere solution is
\[
 (x,r,k)|_{R=R_0}=(R_0\sin t,R_0\cos t,1/R_0),\qquad 0\le t<\pi/2.
\]
Continuous dependence on compact subintervals and monotonicity give, at the vertical point of the shooting arc,
\[
 \liminf_{R\downarrow R_0}x_v\ge R_0,\qquad r_v\to0.
\]
On the second quadrant, while $x\ge0$ and $r_v$ is sufficiently small,
\[
 k\ge D|\cos t|\ge m|\cos t|/(2r_v)
 \quad\Longrightarrow\quad |x_t|\le2r_v/m.
\]
The bound extends to the vertical point by continuity. Hence $x\ge x_v-\pi r_v/m>0$; a first zero is impossible and $g(R)>0$.

Suppose instead that $R_i\to\infty$ with $g(R_i)\ge0$. On the half-arc, $x$ first increases and then decreases,
so $x$ is positive in the interior and nonnegative at the tips. Put $l_i=r(\pi;R_i)$.
Write $B_i=\max x$. The first-quadrant estimate $F\ge R_i^2$ in the proof of
Prop.~\ref{prop:domain} gives, on the upper axial graph $r=\phi(x)$,
\[
 -\frac{d}{dx}\arctan\phi'\ge\frac{R_i^2-2m}{2R_i},\qquad
 B_i\le\frac{\pi R_i}{R_i^2-2m}\longrightarrow0.
\]
For $3\pi/4\le t\le\pi$ we have $k\le B_i/2+m/l_i$, whence
\[
 B_i\ge x(3\pi/4;R_i)-g(R_i)
 =\int_{3\pi/4}^{\pi}\frac{-\cos t}{k}\,dt
 \ge\frac{1}{B_i/2+m/l_i}\int_{3\pi/4}^{\pi}(-\cos t)\,dt
 =\frac{1/\sqrt2}{B_i/2+m/l_i}.
\]
Hence $B_i\to0\Rightarrow l_i\to0$.

On each open shooting arc $x>0$ and $(wx_s)_s=-wx/2$ by the profile equation.
Testing against $\psi^2/x$ for $\psi\in C_c^1(l_i,R_i)$ pulled back by $r$ gives
\[
 \int w(\psi_s^2-\psi^2/2)\,ds=\int wx^2\big((\psi/x)_s\big)^2\,ds\ge0 .
\]
Since $|r_s|\le1$ and $e^{-B_i^2/4}W_1\le w\le W_1$ with $W_1=r^me^{-r^2/4}$, changing variables gives
\[
 e^{-B_i^2/4}\int W_1\psi^2\,dr\le 2\int W_1\psi_r^2\,dr .
\]
Every compact subinterval of $(0,\infty)$ eventually lies in $(l_i,R_i)$. Letting $i\to\infty$
gives the same inequality with prefactor one for every compactly supported test.
Take $\psi=1$ on $[e^{-j},j]$, zero outside $[e^{-2j},2j]$, linear in $\log r$ on the left transition
and in $r$ on the right. These piecewise smooth tests are admissible by approximation.
Since $m\ge1$, the energy is at most $1/j+j^{-2}\int_j^{2j}W_1\to0$,
whereas the squared norm tends to $\int_0^\infty W_1>0$.
Thus $g(R)<0$ for large $R$. Prop.~\ref{prop:domain} and continuity give a closing zero.
\end{proof}

\begin{figure}[htbp]
  \centering
  \includegraphics[width=0.88\linewidth]{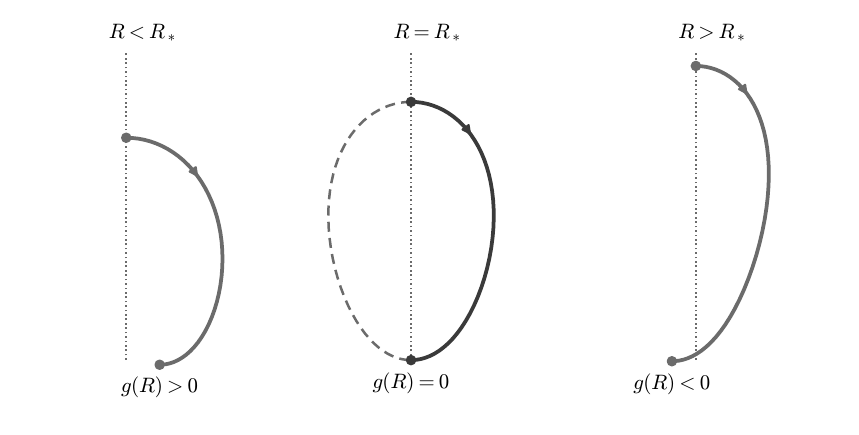}
  \caption{Numerical shooting arcs near the closing radius for $n=2$. The initial point is $(0,R)$; the final point has axial coordinate $g(R)$. The central dashed arc is the reflection. These examples illustrate Prop.~\ref{prop:existence}; they are not used in its proof.}\label{fig:shooting}
\end{figure}

\section{Intrinsic spectral rigidity and angular reduction}
\subsection*{Outline and notation}
The degree-zero gap $\mu^{(3)}_{0,N}<-1/6$ is proved in Secs.~\ref{sec:duality} and \ref{sec:small} in four steps.
\begin{enumerate}
\item \emph{Duality.} Differentiation turns the third Neumann level of $T_0$ into the second Dirichlet level of a divergence-form operator (Lem.~\ref{lem:duality}). Applied after a shift by $\tau=1/6$, it reduces the gap to $\lambda_2(\cD_\tau)>1$.
\item \emph{Substitution.} Writing $F=Uf$, with $U=x/\sqrt{h_\tau}$, turns this into a weighted Poincar\'e inequality for $f$ under one linear constraint (Lem.~\ref{lem:ground}).
\item \emph{Flux criterion.} That inequality follows from a pointwise differential inequality for a single positive function $G$ (Lem.~\ref{lem:super}).
\item \emph{Comparison.} The explicit choice $G=\nu\sqrt x\,J(\beta)$ satisfies it. Its residual, divided by $\sin^2t$, is bounded below by a quadratic polynomial in one variable $\omega$, and the universal width bound of Prop.~\ref{prop:width} reduces positivity to two explicit polynomials in $(\beta,\sigma)$ (Lem.~\ref{lem:residual}, Prop.~\ref{prop:uniform}).
\end{enumerate}
Lem.~\ref{lem:hardy} and Prop.~\ref{prop:quant-gap} assemble the steps. Sec.~\ref{sec:angular} is independent of steps (1)--(4) up to the proof of Theorem~\ref{thm:reduction}: it uses only the geometric bounds of Section~3 and the coordinate eigenfunctions. The following notation is used throughout Secs.~\ref{sec:duality} and \ref{sec:small}.
\begin{center}
\renewcommand{\arraystretch}{1.15}
\begin{tabular}{@{}l>{\raggedright\arraybackslash}p{0.56\linewidth}@{}}
\toprule
Symbol & Meaning\\
\midrule
$\tau=\frac16$, \ $T=1+\tau=\frac76$ & spectral shift (here $T$ is a constant, not the tangent vector)\\
$\beta=r^2/m$, \ $\sigma=1/m\in(0,1]$ & squared radius and dimension parameter; $\beta=2$ is the cylindrical radius\\
$y=x^2/2$, \ $q=\sin^2t$ & axial and angular variables; $0<y<h=\beta/(1+\beta)$\\
$H_*=1+T\beta$, \ $h_\tau=\beta/H_*$ & coefficient of the shifted dual operator $\cD_\tau$\\
$U=x/\sqrt{h_\tau}$, \ $\nu=wx^2$ & substitution factor and resulting weight\\
$V$ & upper bound for the transformed potential $c_\tau$\\
$J(\beta)$, \ $G_a=\nu x^aJ(\beta)$ & radial correction and comparison function; $a=\frac12$ is used\\
$p=(\log V)_\beta$, \ $j=(\log J)_\beta$ & logarithmic derivatives ($j$ is not the angular degree here)\\
$\omega=m\cot t/(xr)$, \ $\xi=1+(\beta-2)\omega$ & variables in which the residual is polynomial\\
\bottomrule
\end{tabular}
\end{center}
\subsection{Intrinsic Jacobi duality and weighted flux comparison}\label{sec:duality}
Along the right half of a profile in $\cS_n$, let $d\sigma_A=w\,ds$ denote Angenent arclength, and write $\partial_A=w^{-1}\partial_s$. The Gaussian curvature of $g_m=w^2(dx^2+dr^2)$ is
\[
 K_A=-w^{-2}\Delta_{\R^2}\log w=\frac{1+m/r^2}{w^2}=\frac{1}{w^2h}.
\]
The intrinsic normal Jacobi operator is $J_A=\partial_A^2+K_A$. In particular $T_0=w^2J_A$, and the Neumann form of $T_0$ is exactly
\[
 Q_N(v)=\int\bigl(K_Av^2-(\partial_Av)^2\bigr)\,d\sigma_A.
\]
For Euclidean normal speed $f$, $v=wf$. The eigenvalue problem is weighted:
\[
 T_0v=\mu v\ \Longleftrightarrow\ J_Av=\mu w^{-2}v.
\]
Ordinary eigenvalues need not coincide; inertia and nullity coincide by the form identity.

The derivative correspondence below is a one-dimensional Sturm--Liouville factorization. Its role here is to identify the weighted Dirichlet problem whose spectral gap controls the geometric Neumann shooting problem.

\begin{lemma}[Intrinsic derivative duality]\label{lem:duality}
Let $\cD=-\partial_A(K_A^{-1}\partial_A)=-w^{-1}\partial_s(wh\partial_s)$ with Dirichlet boundary conditions, with increasing eigenvalues $\lambda_1<\lambda_2<\cdots$ in $L^2(d\sigma_A)$. Then
\[
 \#\{j:\mu^{(j)}_{0,N}>0\}=1+\#\{j:\lambda_j<1\},\qquad
 0\in\spec(0,N)\ \Longleftrightarrow\ 1\in\spec\cD.
\]
In particular $\mu^{(3)}_{0,N}<0$ if and only if $\lambda_2>1$.
\end{lemma}
\begin{proof}
In $L^2(K_A\,d\sigma_A)$ the Neumann pencil $-\partial_A^2v=\eta K_Av$ has $0=\eta_0<\eta_1<\cdots$, with constants at $\eta_0$. Min--max gives $\operatorname{ind}_+(Q_N)=\#\{j\ge0:\eta_j<1\}$. For $\eta>0$, set $F=\partial_Av$, $F|_{\partial}=0$; then
\[
 K_A^{-1}\partial_AF=-\eta v,\qquad
 -\partial_A(K_A^{-1}\partial_AF)=\eta F.
\]
Conversely, $\cD F=\eta F$ with $\eta>0$ gives $v=-K_A^{-1}\partial_AF/\eta$ and $\partial_Av=F$. Thus
\[
 \ker(-\partial_A^2-\eta K_A)_N
 \ \underset{-K_A^{-1}\partial_A/\eta}{\overset{\partial_A}{\rightleftarrows}}\
 \ker(\cD-\eta)_D,
 \qquad \eta_j=\lambda_j\quad(j\ge1).
\]
Since $\cD>0$, the positive count and nullity ($\eta=1$) yield the claim.
\end{proof}

We apply the duality at the desired spectral threshold. Put $\tau=1/6$, $T=1+\tau=7/6$,
$\beta=r^2/m$, $\sigma=1/m$ and $H_*=1+T\beta$. The form of $T_0+\tau I$ replaces $K_A$
by $K_A+\tau w^{-2}$. Thus the same proof replaces $h$ by $h_\tau=\beta/H_*$ and gives
\[
 \mu^{(3)}_{0,N}<-\tau\quad\Longleftrightarrow\quad
 \lambda_2(\cD_\tau)>1,\qquad \cD_\tau=-w^{-1}\partial_s(wh_\tau\partial_s)
\]
with Dirichlet conditions. Choosing the ground-state substitution after this shift keeps the density independent of $\tau$.
The factor $x$ in the substitution below supplies the simple zeros required by the Dirichlet conditions, so that $f$ is unconstrained at the tips.

\begin{lemma}[Shifted ground-state substitution]\label{lem:ground}
Let $U=x/\sqrt{h_\tau}$, $q=\sin^2t$, $\nu=wx^2$ and $F=Uf$ for smooth $f$ on $[0,b]$. Then
\[
 Q_{D,\tau}(F):=\int_0^b w(h_\tau F'^2-F^2)\,ds
 =\int_0^b\nu(f'^2-c_\tau f^2)\,ds,
\]
where
\[
 c_\tau=T-\tfrac12+\frac{T+1/2}{H_*}+\frac{3T\sigma q}{H_*^2}
 \le V:=T-\tfrac12+\frac{T+1/2}{H_*}+\frac{3T\sigma}{H_*^2}.
\]
\end{lemma}
\begin{proof}
Write $u=\sqrt{h_\tau}=r/\sqrt{Tr^2+m}$ and $\mathcal L=w^{-1}\partial_s(w\partial_s)$.
The profile equation gives $\mathcal Lx=-x/2$ and $\mathcal Lr=D$.
Since $h_\tau U'=ux'-xu'$, the mixed derivatives cancel and
\[
 \frac{\cD_\tau U}{U}=h_\tau\left(\frac12+\frac{\mathcal Lu}{u}\right),\qquad
 \frac{\mathcal Lu}{u}=\frac{1/\beta-1/2}{H_*}-\frac{3T\sigma q}{H_*^2}.
\]
Here the second identity follows from $\mathcal Lu=u_r D+u_{rr}q$.
Expanding $F'=U'f+Uf'$ and integrating the cross term gives the stated formula with
$c_\tau=h_\tau^{-1}-1/2-\mathcal Lu/u$. The boundary term $wh_\tau UU'f^2$ vanishes at both tips.
\end{proof}

It remains to control $\int\nu f'^2-\int\nu Vf^2$ on a subspace of codimension one. The next lemma replaces this constrained variational problem by a pointwise inequality for one positive function.

\begin{lemma}[Flux criterion]\label{lem:super}
Let $V>0$ be smooth on the closed half-profile. Suppose $G>0$ on $(0,b)$ satisfies
\[
 -\left(\frac{G'}{\nu V}\right)'\geq\frac{G}{\nu},
\]
and at both endpoints $G\asymp d^{5/2}$, $G'=O(d^{3/2})$, where $d$ is the distance to the endpoint. Then
\[
 \int\nu f'^2\geq\int\nu V f^2\qquad\text{if }\int\nu V f=0
\]
for every smooth $f$ on the closed interval. Here and below unmarked integrals are over $[0,b]$ with measure $ds$.
\end{lemma}
\begin{proof}
Set $P(s)=\int_0^s\nu V f\,du$. Then $P=O(d^3)$, $P'=\nu V f$ and $P(0)=P(b)=0$. The ground-state identity is
\[
 \int\frac{P'^2}{\nu V}-\int\frac{P^2}{\nu}
 =\int\frac{G^2}{\nu V}\bigl((P/G)'\bigr)^2
 +\int\left[-\left(\frac{G'}{\nu V}\right)'-\frac G\nu\right]\frac{P^2}{G}\geq0.
\]
The boundary term $G'P^2/(\nu VG)$ is $O(d^3)$. Integration by parts and Cauchy--Schwarz give
\[
 \left(\int\nu V f^2\right)^2=\left(\int Pf'\right)^2
 \le\int\frac{P^2}{\nu}\int\nu f'^2\le\int\nu V f^2\int\nu f'^2.
\]
The conclusion follows, including the trivial case $f=0$.
\end{proof}

\subsection{Geometric spectral comparison}\label{sec:small}
To apply Lem.~\ref{lem:super} we need an explicit $G$. The endpoint orders there suggest $G=\nu\sqrt x$ times a positive function of the radius. Use $V$ from Lem.~\ref{lem:ground} and the radial factor
\[
 J(\beta)=\sqrt{\frac{10+\beta}{1+\beta}}\,
 \exp\left(\frac{5\sigma(1+2\beta)}{12(1+\beta)^2}\right).
\]
The remark after Prop.~\ref{prop:uniform} explains the role of its two factors. Only its logarithmic derivative enters the comparison. Put
\[
 p=(\log V)_\beta,\qquad j=(\log J)_\beta=
 \tfrac12\left(\frac1{10+\beta}-\frac1{1+\beta}\right)-\frac{5\sigma\beta}{6(1+\beta)^3}.
\]
On the open half-profile define
\[
 z=\frac{x'}x,\quad q=\sin^2t,\quad
 \omega=\frac{m\cot t}{xr},\quad \xi=1+(\beta-2)\omega,\quad \chi=y\xi,
 \quad F_y(\xi)=\xi(1-y\xi/2).
\]
By Props.~\ref{prop:geometry} and \ref{prop:width}, $0<y<h$ and $0<\chi<1$. In particular $\xi>0$ and $q^{-1}=1+2\beta\sigma y\omega^2$.

\begin{lemma}[Axial Hardy deformation]\label{lem:residual}
For $a\in\R$ let $G_a=\nu x^a J(\beta)$ and define its residual
\[
 \mathcal R_a=-\frac{\nu V}{G_a}\left[\left(\frac{G_a'}{\nu V}\right)'+\frac{G_a}{\nu}\right].
\]
In the metric $d\rho=\sqrt V\,ds$, with density $\varpi=\nu\sqrt V$ and $u=G_a/\varpi$, this is the weighted curvature comparison
\[
 \frac{\mathcal R_a}{V}=K_\varpi-1-\frac{\mathcal L_\varpi u}{u},\qquad
 K_\varpi=-\partial_\rho^2\log\varpi,\quad
 \mathcal L_\varpi=\partial_\rho^2+(\partial_\rho\log\varpi)\partial_\rho.
\]
In Euclidean arclength it takes the form
\begin{align}
 \mathcal R_a/q&=C_a+F_y(\xi)+\sigma W_a\omega^2+\sigma L_a\omega,\label{eq:fluxE}\\
 C_a&=\tfrac{a+1}2-V+\beta^{-1}+(2-\beta)(p-j)
 -2\sigma j-4\beta\sigma(j_\beta+j^2-pj),\notag\\
 W_a&=\beta\big[2-a(a+1)+2y(\tfrac{a+1}2-V-(2-\beta)j)\big],\notag\\
 L_a&=2\beta\big[(2+2a)j-(2+a-y)p\big].\notag
\end{align}
\end{lemma}
\begin{proof}
Since $G_a'/(\nu V)=\partial_\rho G_a/\varpi=\partial_\rho u+(\partial_\rho\log\varpi)u$, differentiation gives the curvature identity. For the arclength formula put $b_\nu=(\log\nu)'$, $A_a=(\log(G_a/\nu))'=az+j\beta'$. Directly,
\[
 \mathcal R_a=-b_\nu'-V-A_a'-A_a^2-b_\nu A_a+p\beta'(b_\nu+A_a).
\]
Use $b_\nu=\ell'+2z$, $\ell'=-x\cos t/2-D\sin t$, $\ell''=k^2-mq/r^2-1/2$, $z'=-q\xi/2-z^2$, $\beta'=-2r\sigma\sin t$, and $\beta''=2\sigma q-2r\sigma k\cos t$. Substitution of $k=x\sin t\,\xi/2$ and $z=r\sigma\omega\sin t$ gives \eqref{eq:fluxE} by collecting terms.
\end{proof}

\begin{proposition}[Shifted flux comparison]\label{prop:uniform}
For every real $n\ge2$ and every profile in $\cS_n$, $G_{1/2}$ satisfies $\mathcal R_{1/2}>0$ on $(0,b)$.
\end{proposition}
\begin{proof}
Fix $a=1/2$. Since $0<y\xi<1$ and $\xi>0$, we have
$F_y(\xi)\ge\xi/2\ge\vartheta\xi$ with $\vartheta=2\sigma\beta/(1+\beta)^2\le1/2$.
For
\[
 A=C_a+\vartheta,\quad w_*=W_a/\beta,\qquad
 \ell_*=L_a/(2\beta)+(\beta-2)/(1+\beta)^2
\]
equation~\eqref{eq:fluxE} yields
\[
 \mathcal R_a/q\ge A+2\sigma\beta\ell_*\omega+\sigma\beta w_*\omega^2.
\]
The determinant $D(y)=Aw_*-\sigma\beta\ell_*^2$ is concave in $y$ since $A$ is independent of $y$
and $w_*,\ell_*$ are affine. Here $h=\beta/(1+\beta)$ by Prop.~\ref{prop:width}.
It suffices to prove $D(0),D(h)>0$. Indeed $w_*(0)=5/4$, so $D(0)>0$ already gives $A>0$.
Concavity then gives $D(y)>0$ throughout, and completing the square proves the claim.

\smallskip\noindent
\textit{A two-power comparison.}
For a polynomial $P(z)=\sum_k c_k z^k$, suppose that $c_k\le0$ for $i<k<j$
and $c_k\ge0$ otherwise, where $i<j$. If for some $t>0$
\[
 P(t)>0,\qquad i<\lambda:=tP'(t)/P(t)<j,
\]
then $P$ is positive on the positive axis. Indeed for $v>0$ the function
$k\mapsto v^k$ lies below its secant on $[i,j]$ and above its extension outside.
Multiplication by $c_k t^k$ and summation give
\[
 P(tv)\ge P(t)\left(\frac{j-\lambda}{j-i}v^i+
                      \frac{\lambda-i}{j-i}v^j\right)>0.
\]

\smallskip\noindent
\textit{Application to the two determinants.}
Put $Q=7\beta^2+27\beta+18+27\sigma$ and clear denominators by setting
\begin{align*}
 N_0&=144\beta(1+\beta)^6(10+\beta)^2(7\beta+6)^2Q^2 D(0),\\
 N_h&=432\beta(1+\beta)^{10}(10+\beta)^3(7\beta+6)^4Q^2 D(h).
\end{align*}
These polynomials have bidegrees $(15,5)$ and $(22,6)$. For either $N$, write
$N=\sum_{j=0}^6 n_j(\beta)\sigma^j$. The binomial theorem gives
\[
 N=\sum_{r=0}^6 P_r(\beta)\sigma^r(1-\sigma)^{6-r},\qquad
 P_r=\sum_{j=0}^r\binom{6-j}{r-j}n_j .
\]
We prove $P_r>0$ for each $r$, which includes the endpoint $\sigma=1$.
Only three polynomials need splitting. A superscript $-$ retains powers below
$9$ for $N_0$ and below $7$ for $N_h$, and $+$ retains the remaining powers,
without shifting exponents. For each listed polynomial $P$, expansion gives
negative coefficients precisely for $i<k<j$, with all other coefficients
nonnegative. The last column records the integer $b$ for which
$bP(t)<100tP'(t)<(b+1)P(t)$.
\[
\begin{array}{c|c|c|r@{\qquad\qquad}c|c|c|r}
 N_0&(i,j)&t&b& N_h&(i,j)&t&b\\\hline
 P_0&(12,14)&12&1332&P_0&(18,21)&11&1902\\
 P_1&(12,14)&12&1279&P_1&(19,21)&13&1958\\
 P_2&(12,14)&12&1265&P_2&(19,21)&14&1973\\
 P_3^-&(3,6)&1&556&P_3&(6,10)&6/7&745\\
 P_3^+&(12,14)&12&1267&P_4&(6,10)&5/6&739\\
 P_4^-&(2,6)&5/6&392&P_5&(2,5)&1/2&341\\
 P_4^+&(12,14)&12&1278&P_6^-&(1,5)&1/2&183\\
 P_5&(2,6)&17/22&314&P_6^+&(10,14)&8/5&1297\\
 P_6&(2,5)&3/4&383&&&&
\end{array}
\]
For clarity, the column can be checked using integer sums only. For $t=u/v$,
$M=\deg N$ in $\beta$ and $c_k=[\beta^k]P$, form
$S=\sum c_k u^k v^{M-k}$ and $T=\sum k c_k u^k v^{M-k}$.
For example $P_5$ of $N_0$ is $6n_0+5n_1+4n_2+3n_3+2n_4+n_5$.
At $17/22$ one obtains $314S<100T<315S$.
In every row the two strict inequalities imply $P(t)>0$ and $i<\lambda<j$.
The two-power comparison completes the proof.
\end{proof}

\begin{remark*}[Role of the radial correction $J$]
The factor $J$ is a correction to the simpler comparison function $\nu\sqrt x$, for which $j=0$. In the notation of the preceding proof, with $a=\frac12$, passing from $j=0$ to a general $j$ changes the coefficients of the quadratic lower bound by
\begin{align*}
 A&\longmapsto A+(\beta-2)j-2\sigma j-4\beta\sigma(j_\beta+j^2-pj),\\
 w_*&\longmapsto w_*+2y(\beta-2)j,\qquad
 \ell_*\longmapsto\ell_*+3j.
\end{align*}
Inside the cylindrical radius, where $\beta<2$, a negative $j$ makes both terms containing $\beta-2$ nonnegative. For $\beta>2$ these terms have the opposite sign, so $\beta j$ should be small for large $\beta$. The two factors of $J$ contribute
\[
 -\frac{9}{2(1+\beta)(10+\beta)}\qquad\text{and}\qquad-\frac{5\sigma\beta}{6(1+\beta)^3}
\]
to $j$. Both are negative and $O(\beta^{-2})$. The first does not depend on the dimension. The second is of first order in $\sigma=1/m$, like the last term $3T\sigma/H_*^2$ of $V$, and matters in low dimensions.

Neither factor can be omitted from this argument. At $\beta=\frac12$, $\sigma=1$ (that is, $n=2$), the coefficient $A$, which does not depend on $y$, equals
\[
 -\frac{4024757}{3132036},\qquad -\frac{55867457}{153469764},\qquad
 -\frac{1504385633}{2283254244}
\]
for $J\equiv1$, for the algebraic factor alone, and for the exponential factor alone, respectively. The lower bound is then negative at $\omega=0$. With both factors $A=13540611187/111879457956>0$. The numerical constants in $J$ are not canonical: the proof uses only the positivity of the two determinants $D(0)$ and $D(h)$.
\end{remark*}

\begin{lemma}[Constrained positivity]\label{lem:hardy}
For $F=Uf$ with $f$ smooth and nonzero, $\int\nu V f=0$ implies $Q_{D,\tau}(F)>0$.
\end{lemma}
\begin{proof}
Since $x$ vanishes simply at both tips, $G_{1/2}=\nu\sqrt x J(\beta)$ has the endpoint orders
of Lem.~\ref{lem:super}. Prop.~\ref{prop:uniform} and that lemma give $\int\nu f'^2\ge\int\nu V f^2$.
By Lem.~\ref{lem:ground},
\[
 Q_{D,\tau}(F)\ge\int\nu(V-c_\tau)f^2
 =3T\sigma\int\frac{\nu\cos^2t}{H_*^2}f^2>0,
\]
as $\cos t$ has just one interior zero.
\end{proof}

\begin{proposition}[Quantitative spectral rigidity]\label{prop:quant-gap}
For every real $n\ge2$ and every profile in $\cS_n$, $\mu^{(3)}_{0,N}<-1/6$.
\end{proposition}
\begin{proof}
In the span of the first two Dirichlet eigenfunctions of $\cD_\tau$, choose a nonzero $F$
satisfying $\int\nu V(F/U)=0$. This is one linear constraint, and $F/U$ is smooth since $U$
has simple endpoint zeros. Lem.~\ref{lem:hardy} gives
\[
 \lambda_2(\cD_\tau)-1\ge Q_{D,\tau}(F)\big/\int wF^2>0 .
\]
Shifted duality now proves the assertion.
\end{proof}

\subsection{Universal angular spectral gaps}\label{sec:angular}
Return to the operator $\mathcal A$ of Sec.~\ref{sec:setting}. Put $u=m/r^2$ and $B_0=w\cos t$. All arguments apply to real $n\ge2$. At $n=2$, the identity $\mathcal A1=0$ yields $T_1 1=1$, recovering the two additional angular eigenfunctions proportional to $w^{-1}\cos\varphi$ and $w^{-1}\sin\varphi$ of Berchenko-Kogan \cite[Theorem~6.1]{BKBounds}, where $\varphi$ is the ambient angular coordinate. Their eigenvalue is $+1$ in our convention, or $-1$ in the convention of \cite{BKBounds}. The gap estimates below complement the degree-zero gap of Prop.~\ref{prop:quant-gap} and control all positive angular degrees.

\begin{lemma}[Coordinate and protected eigenfunctions]\label{lem:protected}
Let $\mathcal L=\partial_s^2+\ell'\partial_s$, $S_0=x^2+r^2-2n$ and $C_0=w\sin t$.
Then
\[
 \mathcal Lx=-x/2,\qquad \mathcal Lr=D,\qquad \mathcal L S_0=-S_0,
 \qquad \mathcal A(wf')=w(\mathcal L f)'.
\]
The periodic spectra of $-\mathcal L$ and $-\mathcal A$ coincide. Their first three levels are $0,1/2,1$, simple, with $-\mathcal L$ eigenfunctions $1,x,S_0$.
The first two Neumann eigenfunctions of $\mathcal A$ are $1,B_0=w\cos t$ with eigenvalues $0,-1/2$, and $B_0'=-wx/2$.
The first Dirichlet eigenfunctions of $T_0,T_1$ are respectively $C_0,wS_0'$ with eigenvalues $1/2,0$.
\end{lemma}
\begin{proof}
The vector profile equation is $p''=\nabla\log w-\ell'p'$, so $\mathcal Lp=\nabla\log w$.
The product rule and $|p'|^2=1$ give $\mathcal L(x^2+r^2)=2n-x^2-r^2$.
The intertwining identity follows from $(wf')'=w\mathcal L f$. For a nonzero eigenvalue of $\mathcal A$, say $\mathcal Av=\lambda v$, the inverse map is $f=v'/(\lambda w)$, since $f'=v/w$ and $\mathcal L f=\lambda f$. The two periodic kernels are constants by integration of their divergence forms.
By Prop.~\ref{prop:geometry} and its proof, $x$ has two zeros per period and $S_0$ has exactly two zeros:
$r^2+x^2$ is strictly monotone on each half, with minimum below $2n$ and maximum above $2n$.
Periodic Sturm oscillation \cite{MW} places these two eigenfunctions at the first two nonzero levels, which are distinct.

Now $B_0=wx'$, $C_0=-wr'$, and $D'=-(1/2+m/r^2)r'$ in arclength.
The intertwining identity gives $\mathcal AB_0=-B_0/2$, $\mathcal AC_0=-(1/2+m/r^2)C_0$ and
$\mathcal A(wS_0')=-wS_0'$. The formula for $B_0'$ follows from $\mathcal Lx=-x/2$.
The boundary conditions follow from reflection, and $B_0$ has one interior zero whereas $C_0$ and $S_0'$
have none on the open half-profile. Neumann and Dirichlet oscillation give the assertions.
\end{proof}

The next lemma is the common tool for the Dirichlet gap and the third Neumann level: it bounds an eigenvalue from below by a pointwise estimate on one positive function.

\begin{lemma}[Weighted derivative comparison]\label{lem:weighted}
Let $\rho>0$ be smooth in $(0,b)$ and equal near either endpoint to $d^2$ times a smooth positive function of the endpoint distance $d$. Put
$\mathcal L_\rho=\partial_s^2+(\log\rho)'\partial_s$ and
$\mathcal H_\rho=-\mathcal L_\rho-(\log\rho)''$.
Suppose $-\mathcal L_\rho f=\lambda f$ with $f$ smooth, nonconstant and even at each tip.
For any smooth positive interior function $a$ with $a'/a=O(d^{-1})$, $a''/a=O(d^{-2})$, one has, with $q=f'$,
\[
 \lambda\int\rho q^2=\int\rho a^2((q/a)')^2+
 \int\rho\,\frac{\mathcal H_\rho a}{a}q^2 .
\]
In particular, $\mathcal H_\rho a>ca$ in the interior implies $\lambda>c$.
\end{lemma}
\begin{proof}
Differentiate to get $\mathcal H_\rho q=\lambda q$, multiply by $\rho q$ and complete the square after integration by parts. Since $q=O(d)$ and $q'=O(1)$, both boundary terms $\rho qq'$ and $\rho(a'/a)q^2$ are $O(d^3)$ and all integrals converge.
\end{proof}

\begin{proposition}[Dirichlet gap]\label{prop:dirgap}
$\mu^{(2)}_{0,D}<-1/4$ on every profile in $\cS_n$.
\end{proposition}
\begin{proof}
The ground-state transformation $v=C_0 f$ turns $1/2-T_0$ into the nonnegative weighted Laplacian
$-\partial_s^2-b_0\partial_s$, with $\rho_D=w\sin^2t$, $b_0=(\log\rho_D)'$. Its first nonzero level $\lambda$
corresponds to $\mu^{(2)}_{0,D}=1/2-\lambda$. The quotient $f=v/C_0$ is smooth and even at each tip by odd reflection and the simple zeros of $C_0$. Write $\mathcal H=\mathcal H_{\rho_D}$ and $K_D=-b_0'$.
Using $k'+\ell'k=-u\sin t\cos t$ and $\ell''=k^2-u\sin^2t-1/2$,
\[
 K_D=\frac12+u(1+\cos^2t)+\left(1+\frac2{\sin^2t}\right)k^2-\frac{kx}{\sin t},\qquad
 r''+b_0r'=D-2k\cos t.
\]
Consequently, completing squares twice,
\begin{align*}
 \frac{\mathcal H r}r-\frac12
 &=\frac12+u\cos^2t+\left(1+\frac2{\sin^2t}\right)k^2-\frac{kx}{\sin t}+\frac{2k\cos t}r\\
 &\ge\frac12+\frac{m-1}{r^2}\cos^2t+2(k/\sin t)^2-xk/\sin t
 \ge\frac12-\frac{x^2}{8}>\frac14,
\end{align*}
by Prop.~\ref{prop:geometry}. Lemma~\ref{lem:weighted} with $a=r$ gives $\lambda>3/4$, as required.
\end{proof}

\begin{proposition}[Radial moment]\label{prop:moment}
With $\mathcal L=\partial_s^2+\ell'\partial_s$,
\[
 \frac{\int wr^2\cos^2t\,ds}{\int w\cos^2t\,ds}
 =2m+2\frac{\int wx^2\sin^2t\,ds}{\int wx^2\,ds}<2n.
\]
\end{proposition}
\begin{proof}
By the coordinate identities of Lem.~\ref{lem:protected} and the product rule,
\[
 \mathcal L(x^2)=2\cos^2t-x^2,\qquad\mathcal L(r^2)=2m+2\sin^2t-r^2.
\]
Since $(x^2)'=(r^2)'=0$ at the endpoints, weighted self-adjointness gives
\[
 \begin{aligned}
 \int w[r^2\mathcal L(x^2)-x^2\mathcal L(r^2)]=0
 &\ \Longrightarrow\ \int wr^2\cos^2t=\int wx^2(m+\sin^2t),\\
 \int w\mathcal L(x^2)=0&\ \Longrightarrow\ \int w\cos^2t=\tfrac12\int wx^2.
 \end{aligned}
\]
Divide, using $\sin^2t<1$ off the vertical point.
\end{proof}

\begin{proposition}[Generalized angular cutoff]\label{prop:cutoff}
Let $\Lambda_1>\Lambda_2>\cdots$ be the Neumann eigenvalues of
\[
 (\mathcal A+1)v=\Lambda r^{-2}v.
\]
There are exactly two positive levels and no zero level. Moreover,
\[
 \Lambda_2\le m+\frac{\int wx^2\sin^2t\,ds}{\int wx^2\,ds}<n,
 \qquad \mu^{(2)}_{2,N}\le-\frac1{2n}.
\]
\end{proposition}
\begin{proof}
Use $d\mu=w^{-1}ds$, $b_1=B_0/\|B_0\|$ and $M_B=\int r^2b_1^2\,d\mu<2n$ by Prop.~\ref{prop:moment}.
Prop.~\ref{prop:third-gap} below is independent of this argument.
It gives $\mathcal A+1\le-1/2$ on $\{1,b_1\}^\perp$, so the pencil has two positive levels and no kernel by min--max.
For $v\perp1$ put $z=|\langle v,b_1\rangle|^2$. The spectral decomposition and Cauchy--Schwarz give
\[
 \langle(\mathcal A+1)v,v\rangle\le z-\tfrac12\|v\|^2,\qquad
 z\le M_B\int r^{-2}v^2\,d\mu .
\]
Since $z\le\|v\|^2$, the first bound is at most $z/2$, giving $\Lambda_2\le M_B/2$ on this codimension-one subspace.
For $T_2$ we obtain directly
\[
 \langle T_2v,v\rangle\le\left(1-\frac{n+1}{2n}\right)z-\tfrac12\|v\|^2
 \le-\frac{1}{2n}\|v\|^2 .
\]
Min--max gives the claim.
\end{proof}

\begin{proposition}[Third Neumann level]\label{prop:third-gap}
Let $0<\gamma_1<\gamma_2<\cdots$ be the nonzero Neumann eigenvalues of $-\mathcal A$ on a profile in $\cS_n$, $n\ge2$ real, and put $d_0=m/R^2$. Then $\gamma_1=1/2$ and, for every $0<\alpha\le1$,
\[
 \gamma_2\ge 1+\frac\alpha2+\min\left\{d_0,\ \frac{(2-\alpha(\alpha+1))(1+d_0)}{2}\right\}.
\]
In particular $\gamma_2>3/2$.
\end{proposition}
\begin{proof}
By Lem.~\ref{lem:protected}, $\gamma_1=1/2$ with eigenfunction $B_0$. Let $f$ be a Neumann eigenfunction of $-\mathcal A$ with eigenvalue $\gamma\notin\{0,1/2\}$. By the inverse correspondence in Lem.~\ref{lem:protected},
$F=f'/w$ satisfies $-\mathcal LF=\gamma F$ with Dirichlet conditions.
Since $-\mathcal Lx=x/2$ and $x>0$ inside, division by $x$ gives
\[
 g=F/x,\qquad -\mathcal L_\nu g=(\gamma-\tfrac12)g,\qquad \nu=wx^2.
\]
The quotient $g$ is smooth and even at the tips by odd reflection. It is nonconstant, since otherwise $f\in\operatorname{span}\{1,B_0\}$. Apply Lemma~\ref{lem:weighted} to $g$ with $\rho=\nu$, writing $\mathcal H=\mathcal H_\nu$ and $K_\nu=-(\log\nu)''$.
Using $x''=-k\sin t$ and $\ell''=k^2-u\sin^2t-1/2$,
\[
 K_\nu=\tfrac12+u\sin^2t-k^2+\frac{2k\sin t}{x}+\frac{2\cos^2t}{x^2}.
\]
Since $\mathcal Lx=-x/2$ for $\mathcal L=\partial_s^2+\ell'\partial_s$ (Lem.~\ref{lem:protected}), we have $\mathcal L_\nu x=-x/2+2\cos^2t/x$. For $a=x^\alpha$ and $\chi=xk/\sin t$,
\[
 \frac{\mathcal Ha}{a}
 =\frac{1+\alpha}{2}+u\sin^2t
 +\frac{(2\chi-\chi^2)\sin^2t}{x^2}
 +\frac{(2-\alpha(\alpha+1))\cos^2t}{x^2}.
\]
By Prop.~\ref{prop:geometry}, $0<\chi<1$, and by Prop.~\ref{prop:width}, $x^{-2}>(1+u)/2$; also $u\ge d_0$. Hence
\[
 \frac{\mathcal Ha}{a}\ge\frac{1+\alpha}{2}+\min\left\{d_0,\frac{(2-\alpha(\alpha+1))(1+d_0)}2\right\}.
\]
The simple zeros of $x$ give the required endpoint bounds for $a=x^\alpha$. Applying the comparison to $\lambda=\gamma-\tfrac12$ and adding $1/2$ gives the claimed bound. For $\alpha=1$ the interior potential strictly exceeds $1$, so $\gamma_2>3/2$.
\end{proof}

The third-level estimate also gives a direct degree-zero comparison when the radii are close to the cylindrical radius. Indeed, by min--max, for $d_0=m/R^2$ and $d_1=m/l^2$,
\[
 \mu^{(3)}_{0,N}\le 1+d_1-\gamma_2
 \le d_1-\tfrac38-\min\{d_0,\tfrac{11}{32}(1+d_0)\}.
\]
In particular, along any sequence with $d_0,d_1\to1/2$ this gives
$\limsup\mu^{(3)}_{0,N}\le-3/8$.

\begin{proof}[Proof of Thm.~\ref{thm:reduction}]
By spherical harmonic decomposition and reflection (Sec.~\ref{sec:setting}, App.~\ref{app:F1}),
\[
 T_j=T_0-j(j+n-2)/r^2,\qquad \text{periodic sector}=N\oplus D
\]
with multiplicities $d_j$. Thm.~\ref{main:gap} and Lem.~\ref{lem:protected} give three positive levels and no zero for $j=0$. For $j=1$, $T_1=\mathcal A+1$ has Neumann positive levels $1,1/2$ and no kernel (comparison with $T_0$). The rotation velocity $(-r,x)$ has normal component $x\cos t-r\sin t=S_0'/2$, so Lem.~\ref{lem:protected} identifies its weighted representative as the first Dirichlet eigenfunction of $T_1$. For $j\ge2$, strict operator comparison gives $\mu^{(1)}_{j,D}<0$.

For $j\ge2$, Prop.~\ref{prop:cutoff} and congruence of forms give
\[
 \Lambda_2<n<a_j\ \Longrightarrow\ \mu^{(2)}_{j,N}<0,
 \qquad \operatorname{sgn}\mu^{(1)}_{j,N}=\operatorname{sgn}(\Lambda_1-a_j).
\]
The resulting counts per angular harmonic (before multiplying by $d_j$) are
\[
 \begin{array}{c|cc|cc}
 &\multicolumn{2}{c|}{N}&\multicolumn{2}{c}{D}\\
 j&\#(+)&\#(0)&\#(+)&\#(0)\\\hline
 0&2&0&1&0\\
 1&2&0&0&1\\
 j\ge2&\mathbf1_{\{a_j<\Lambda_1\}}&\mathbf1_{\{a_j=\Lambda_1\}}&0&0
 \end{array}
\]
Multiplication by $d_j$ and summation prove the formulas. The Rayleigh quotient gives $\Lambda_1\le R^2$ since $r\le R$. The $n$ rotation fields mix the axis with the $n$ transverse coordinates and span the degree-one Dirichlet kernel.
\end{proof}

\section{Geometric classification}
\subsection{Geometry without a reflection assumption}\label{sec:unconditional}

An \emph{embedded self-shrinking torus of revolution} is a compact embedded self-shrinker
$\Sigma^n\subset\R^{n+1}$, $n\ge2$, diffeomorphic to $S^1\times S^{n-1}$ and invariant under the group
$G\cong SO(n)$ of rotations about some line $\ell$. Angenent's torus \cite{An} is one, in every dimension
$n\ge2$.

\begin{lemma}[Normalisation]\label{lem:normal}
Let $\Sigma$ be an embedded self-shrinking torus of revolution. Then $0\in\ell$. In coordinates $X=(x,r\omega)$
with axis $\ell$, the curve $\gamma=\Sigma\cap\{(x,r,0,\dots,0):r\ge0\}$ is a smooth simple closed curve in
$\{r>0\}$, it generates $\Sigma$, and it satisfies the profile equation.
\end{lemma}

\begin{proof}
Write $\ell=p+\R e$ with $|e|=1$ and $p\perp e$. Let $J\in O(n+1)$ fix $e$ and act on $e^\perp$ as the rotation
by $\pi$ in a $2$-plane containing $p$ (any $2$-plane if $p=0$); then $Jp=-p$, $J^2=1$, and
$\rho(X)=JX+2p$ is the rotation by $\pi$ about $\ell$ in that plane, an element of $G$. As an isometry of the
compact embedded hypersurface $\Sigma$ that preserves the region it bounds, $\rho$ satisfies $H(\rho X)=H(X)$
and $\nu(\rho X)=J\nu(X)$. The shrinker equation at $X$ and at $\rho X$ gives
\[
  \langle X,\nu\rangle=\langle JX+2p,J\nu\rangle=\langle X,\nu\rangle-2\langle p,\nu\rangle .
\]
So $p$ is tangent to $\Sigma$ everywhere, and the function $\langle X,p\rangle$ has gradient $p$ on $\Sigma$. A
function on a compact manifold has a critical point, so $p=0$.

The group $G$ fixes $\ell$ pointwise, and every other orbit is a round $(n-1)$-sphere meeting the closed
half-plane $\bar H=\{(x,r,0,\dots,0):r\ge0\}$ in exactly one point, orthogonally. Away from $\ell$, $\Sigma$ is
therefore locally the product of $\gamma$ with the orbits, so $\gamma\setminus\ell$ is a smooth $1$-manifold.
If $q\in\Sigma\cap\ell$, then $T_q\Sigma$ is a $G$-invariant hyperplane, hence $e^\perp$, because $G$ acts
irreducibly on $e^\perp$. Near $q$, $\Sigma$ is then the graph over $e^\perp$ of a $G$-invariant function, of the
form $x=\phi(r)$, so near $q$ the curve $\gamma$ is an arc ending at $q$. Hence $\gamma$ is a compact
$1$-manifold whose boundary is $\Sigma\cap\ell$. It is connected: a decomposition of $\gamma$ into disjoint
closed sets gives one of $\Sigma=G\cdot\gamma$. If $\gamma$ were an arc, $\Sigma$ would be homeomorphic to
$S^n$, which has $H_1=0$, unlike $S^1\times S^{n-1}$. So $\gamma$ is a closed curve in $\{r>0\}$, simple because
$\Sigma$ is embedded. Since $0\in\ell$, the shrinker equation for the hypersurface generated by $\gamma$ is the
profile equation (see App.~\ref{app:F1}). The first part is standard; compare Section~2 of \cite{Duan}.
\end{proof}

In the rest of this section and in Sec.~\ref{sec:reflection}, $\Sigma$ is an embedded self-shrinking torus
of revolution with profile $\gamma$, as in Lem.~\ref{lem:normal}. We assume neither convexity nor symmetry.

\begin{lemma}[Axial graphs; Kleene--M\o ller]\label{hyp:A}
The function $x|_\gamma$ takes both signs and has exactly two critical points, one in $\{x>0\}$ and one in
$\{x<0\}$. Equivalently, $\gamma\setminus\{x=\min x,\max x\}$ consists of two graphs $r=u_\pm(x)$ over the
open interval $I^\circ=(x_-,x_+)$, where $I=x(\gamma)=[x_-,x_+]$ and $x_-<0<x_+$, and $u_+>u_->0$ there.
\end{lemma}

\begin{proof}
For $\mathcal L=\Delta-\frac12\langle X,\nabla\cdot\rangle$,
\[
 \mathcal LX=-X/2\ \Longrightarrow\ \int_\Sigma x\,e^{-|X|^2/4}=0
 \ \Longrightarrow\ x_-<0<x_+.
\]

The critical points of $x|_\gamma$ are its vertical points, where $x_s=\cos\theta=0$. None of them lies on
$\{x=0\}$: the line $\{x=0\}$ solves the profile equation with $\theta=\pm\frac\pi2$, so by uniqueness $\gamma$
would be that line. Hence the maximum $x_+$ of $x|_\gamma$ is attained at a vertical point in $\{x>0\}$ and
its minimum $x_-$ at one in $\{x<0\}$. A closed embedded solution has no two vertical points in $\{x>0\}$
\cite[Proposition~2(2)]{KM}. Applied to the reflection of $\gamma$, which is also a closed embedded solution,
this gives the same in $\{x<0\}$. Hence $x|_\gamma$ has exactly two critical points. Off them, $\gamma$
consists of two arcs on which $x$ is strictly monotone, i.e.\ two graphs over $I^\circ$. They are disjoint
since $\gamma$ is embedded, so one lies above the other. This is Lemma~2.2 of \cite{PW}. The numbering of
\cite{KM} is that of arXiv:1008.1609v2.
\end{proof}

By Lem.~\ref{hyp:A}, $u_\pm$ extend continuously to $I$, with common values at the endpoints, the
two points where the tangent is vertical. At $x_+$ we have $u_+'\to-\infty$ and $u_-'\to+\infty$, and at
$x_-$ the signs are reversed. Both graphs satisfy
\[
  \frac{u''}{1+u'^2}=\frac{xu'-u}2+\frac mu .
\]
Put $F_\pm=u_\pm^2-xu_\pm u_\pm'$.

\begin{lemma}\label{lem:axial-identities}
For a solution $u$ of the graph equation, with $F=u^2-xuu'$:
\begin{gather*}
  2uu''=(1+u'^2)(2m-F),\qquad F''-\tfrac x2(1+u'^2)F'=xu'u''(F-2n),\\
  (u^2)''-\tfrac x2(u^2)'+u^2-2m=(2n-F)\,u'^2 .
\end{gather*}
\end{lemma}

\begin{proof}
Direct differentiation, substituting the graph equation for $u''$.
\end{proof}

\begin{proposition}[Comparison; Perdomo--Wei]\label{hyp:F}
$F_-<2n<F_+$ on $I^\circ$.
\end{proposition}

\begin{proof}
We give a graph maximum-principle proof of this comparison. Write $u=u_\pm$, $F=u^2-xuu'$ and $G=F-2n$.
By Lem.~\ref{lem:axial-identities} and $F'=u'F/u-xuu''$, the function $G$ solves
\[
 G''+\left(\frac{u'}uG-\frac x2(1+u'^2)\right)G'-\frac{u'^2}{u^2}FG=0.
\]
At both endpoints, $F_+\to+\infty$ and $F_-\to-\infty$, by the signs of the vertical slopes and $x_-<0<x_+$.
On the upper graph,
\[
 F=0\ \Longrightarrow\ u''=m(1+u'^2)/u>0,\quad F'=-xuu'',
 \qquad F(0)=u(0)^2>0.
\]
The zero-crossing signs (upward for $x<0$, downward for $x>0$), together with positive endpoint limits, exclude all zeros of $F_+$.
On a negative component of $G_+$, or a positive component of $G_-$, the zeroth-order coefficient $-u'^2F/u^2\le0$, since respectively $F_+>0$ or $F_->2n$. Each component is compactly contained in $I^\circ$ with $G|_{\partial}=0$. The maximum principle for $-G_+$ or $G_-$ excludes both. Thus
\[
 G_+\ge0,\quad G_-\le0,\qquad G=G'=0\ \Longrightarrow\ G\equiv0\quad\bot
\]
by ODE uniqueness and the endpoint limits. Hence $G_+>0>G_-$.
\end{proof}

We write $\Lx v=-v''+\frac x2v'=-e^{x^2/4}(e^{-x^2/4}v')'$, self-adjoint in $L^2(e^{-x^2/4}dx)$ with Dirichlet
conditions on an interval, and $\mathcal A_x=1-\Lx$.

\begin{proposition}[Gaussian comparison; after Duan]\label{prop:gaussian}
$\lambda_1(\Lx;I)>1$.
\end{proposition}

\begin{proof}
The comparison function $h$ below is Duan's (his Proposition~4), used there for $n=2$.
Let $h=u_+^2-u_-^2$, so $h>0$ on $I^\circ$ and $h=0$ at $x_\pm$. Subtracting the third identity of
Lem.~\ref{lem:axial-identities} for $u_+$ and for $u_-$ gives
\[
  h-\Lx h=(2n-F_+)u_+'^2-(2n-F_-)u_-'^2\le0 ,
\]
with strict inequality wherever $u_+'\ne0$. So $\Lx h\ge h$.

Let $\varphi>0$ be the first Dirichlet eigenfunction. At either endpoint $x_\pm$ the profile has
a nondegenerate vertical tangent, since $|x_{ss}|=|x_\pm|/2>0$. Thus $h$ vanishes like the square root of the
endpoint distance, whereas $\varphi$ vanishes linearly. The quotient $h/\varphi$ attains a positive interior
minimum $c$. If $\lambda_1\le1$, then $h-c\varphi\ge0$ and $\Lx(h-c\varphi)\ge h-c\varphi\ge0$.
The interior zero forces equality everywhere by the strong minimum principle, contradicting the endpoint behaviour.
\end{proof}

\begin{proposition}[Strict convexity and radial graphicality; after Duan]\label{prop:G-from-F}
The profile $\gamma$ is strictly convex, i.e.\ its curvature vanishes nowhere. The upper graph $u_+$ is
strictly concave and the lower graph $u_-$ strictly convex. In particular $r|_\gamma$ has exactly two critical
points, its maximum $R$ and its minimum $l>0$. Moreover $u_+(0)>\sqrt{2n}$ and $u_-(0)<\sqrt{2m}$.
\end{proposition}

The argument for the lower graph is that of Duan (his Proposition~4) for $n=2$, with
Prop.~\ref{hyp:F} in place of Duan's bounds on the two graphs.

\begin{proof}
By \eqref{eq:axial-sign} and Prop.~\ref{hyp:F}, $u_+''<0$.
At any stationary point of $u=u_-$, $u''=m/u-u/2$ is nonzero by uniqueness of the cylindrical solution.
A local maximum would therefore lie above $\sqrt{2m}$ and, by the endpoint slopes, have a local minimum
below $\sqrt{2m}$ on each side. On the intervening component $J$ of $\{u>\sqrt{2m}\}$ containing the maximum,
$v=u^2-2m$ is positive with zero boundary data and
\[
 (1-\Lx)v=(2n-F_-)u'^2\ge0.
\]
Its Rayleigh quotient gives $\lambda_1(\Lx;I)\le\lambda_1(\Lx;J)\le1$, contradicting Prop.~\ref{prop:gaussian}.
Hence $u$ has a single critical point, a minimum.

Write $p=u'$. Near both endpoints $p'>0$ by the graph equation, since $xp\to+\infty$.
At any zero of $p'$ the differentiated equation gives $p''=-m(1+p^2)p/u^2$.
To the left of the minimum every such crossing would be upwards, to the right downwards.
Both are excluded by the endpoint signs. Thus $u_-''>0$.
The vertical tangents have nonzero curvature, so the two graphs form a strictly convex curve.
The bounds at zero follow from $u_-''(0)>0$ and $u_+(0)^2=F_+(0)>2n$.
\end{proof}

\begin{remark}
The convexity argument allows components of $\{u_-^2>2m\}$ to meet $\partial I$; it does not require either vertical tangent to lie below the cylindrical radius.
\end{remark}

\begin{proposition}\label{prop:into-S}
Let $n\ge2$. If $\Sigma$ is symmetric under $x\mapsto-x$, then $\Sigma\in\cS_n$.
\end{proposition}

\begin{proof}
By Lem.~\ref{lem:normal} the profile is simple, closed and solves \eqref{eq:profile}.
Prop.~\ref{prop:G-from-F} gives nonvanishing curvature. Reflection symmetry supplies the last condition in Definition~\ref{def:S}.
\end{proof}

\subsection{Reflection symmetry in every dimension}\label{sec:reflection}

We use Duan's tangent-angle equation (Proposition~7 of \cite{Duan}) and his linear comparison weight in every dimension. The additional chord midpoint estimate and the upper-graph comparison control the potentially negative terms on the inner arc. No algebraic positivity certificate is required.

By Prop.~\ref{prop:G-from-F}, $\gamma\setminus\{r=l,R\}$ consists of two arcs, $\{x=f(r)\}$ on the
right and $\{x=-g(r)\}$ on the left, with $f,g\in C^\infty(l,R)\cap C^0[l,R]$ and $f+g>0$ on $(l,R)$. (In this
section $g$ denotes this function, not the shooting function, and $\beta$ denotes an angle, not $r^2/m$.) Put
$\alpha=\arctan f'$ and $\beta=\arctan g'$. Throughout this section primes denote $d/dr$, and
\[
 \Omega=\frac{f+g}{2}>0,\quad \eta=\frac{f-g}{2},\quad H=|\eta|,
 \quad \Pi=\frac{f'+g'}2,\quad \delta=\frac{f'-g'}2,\quad q=\alpha-\beta.
\]
As before $D=m/r-r/2$.

\begin{figure}[htbp]
  \centering
  \includegraphics[width=0.72\linewidth]{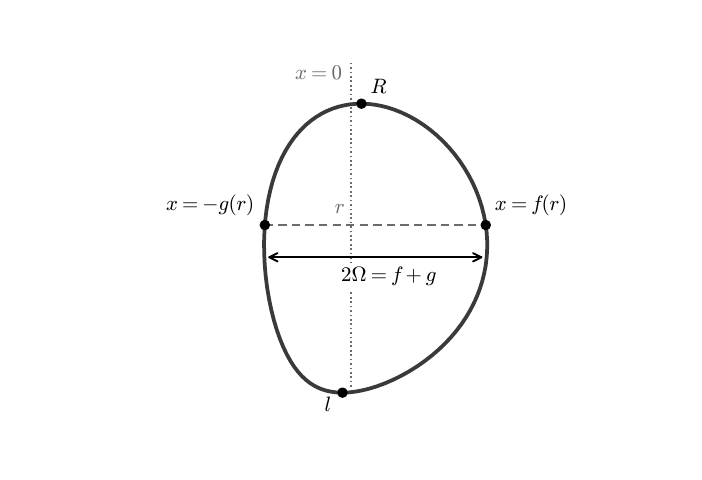}
  \caption{Schematic radial graphs before the reflection argument: $x=f(r)$ and $x=-g(r)$, with separation $2\Omega=f+g$. This is a diagram of the notation, not an example of an asymmetric shrinking solution.}\label{fig:reflection}
\end{figure}

\begin{lemma}\label{lem:graph}
On $(l,R)$, $\alpha'=-Df'-\frac f2$ and $\beta'=-Dg'-\frac g2$. As $r\to l$, $\alpha,\beta\to\frac\pi2$; as
$r\to R$, $\alpha,\beta\to-\frac\pi2$.
\end{lemma}

\begin{proof}
Where $f'\ne0$, use $r=\phi(x)$, $\phi'=1/f'$, $\phi''=-f''/f'^3$ in the graph equation:
\[
 \frac{f''}{1+f'^2}=-Df'-f/2=\alpha'.
\]
Continuity extends this to $f'=0$; oddness under $f\mapsto-f$ gives the equation for $g$. At the upper and lower tips, respectively, the horizontal tangent and the right/left arc orientations give
\[
 \lim_{r\uparrow R}f'=\lim_{r\uparrow R}g'=-\infty,\qquad
 \lim_{r\downarrow l}f'=\lim_{r\downarrow l}g'=+\infty.
\]
\end{proof}

\begin{lemma}\label{lem:width}
$|I|<151/50$ and $0<\Omega<151/100$.
\end{lemma}
\begin{proof}
Conjugate $\Lx$ by $u=e^{x^2/8}v$ to $-\partial_x^2+x^2/16-1/4$. If $|I|\ge L=151/50$, choose an
interval $[c-L/2,c+L/2]\subset I$ with $|c|\le L/2$ (since $0\in I$). The sine Dirichlet test gives
\[
 \lambda_1(\Lx;I)\le\frac{\pi^2}{L^2}-\frac14+\frac{L^2}{16}\left(\frac13-\frac1{2\pi^2}\right)<1,
\]
where the last strict inequality follows on replacing $\pi$ by $22/7$ (both terms are increasing in $\pi$).
This contradicts Prop.~\ref{prop:gaussian}. The half-width is bounded by $|I|/2$.
\end{proof}

\begin{remark}\label{rem:W}
Since $\Lx(x^2-2)=x^2-2$, for an interval symmetric about $0$ the condition $\lambda_1(\Lx;I)>1$ is equivalent to
$\max_I|x|<\sqrt2$. Numerical profiles suggest that Lem.~\ref{lem:width} is not sharp.
\end{remark}

For $q\in(-\pi,\pi)$ define the secant coefficient
\[
  a=\int_0^1\frac{d\tau}{1+(g'+\tau(f'-g'))^2},\qquad\text{so that}\qquad f'-g'=\frac qa,\quad 0<a\le1 .
\]
By Lem.~\ref{lem:graph}, $q$ extends continuously to $[l,R]$ with $q(l)=q(R)=0$. Moreover $f\equiv g$ if and
only if $q\equiv0$, since $\alpha'=\beta'$ and $f'=g'$ give $f=g$.

\begin{lemma}\label{lem:qeq}
On $(l,R)$,
\[
  q''+\frac Daq'-\frac1a\Bigl(\frac m{r^2}+D\frac{a'}a\Bigr)q=0 .
\]
Where $0<q<\pi$,
\[
  \frac{a'}a=2D\Pi^2+\Omega\Pi+\frac{q'}qE,\qquad E=1-q\cot q-\frac q2(f'-g')\le1-\frac q{\sin q}\le0 .
\]
\end{lemma}

\begin{proof}
Subtracting the equations of Lem.~\ref{lem:graph} gives $q'=-Dq/a-(f-g)/2$. Differentiating, with
$D'=-m/r^2-\frac12$ and $(f-g)'=q/a$, gives the first identity.

For the second, $a=q\cos\alpha\cos\beta/\sin q$, so $a'/a=q'(1/q-\cot q)-f'\alpha'-g'\beta'$. Write $f'=\Pi+\delta$,
$g'=\Pi-\delta$, $f=\Omega+\eta$ and $g=\Omega-\eta$. Then
\[
  -f'\alpha'-g'\beta'=2D\Pi^2+\Omega\Pi+\delta(2D\delta+\eta),\qquad\text{and}\qquad 2D\delta+\eta=-q'.
\]
For the sign of $E$: $\cos\alpha\cos\beta\le\cos^2\frac q2$, so $f'-g'\ge2\tan\frac q2$, and
$\cot q+\tan\frac q2=1/\sin q$.
\end{proof}

\begin{lemma}[Chord midpoint bound]\label{lem:midpoint}
Put $W=151/50$. Then $H<2$ and
\begin{equation}\label{eq:loss}
 \frac{\Omega^2}{8}+\frac{H^2}{12}\le\frac{22801}{48000}<\frac12.
\end{equation}
\end{lemma}
\begin{proof}
By Lem.~\ref{lem:width}, $0<\Omega<W/2$ and $\Omega+H<W$. If the chord meets the axis, $H\le\Omega<2$. Otherwise, after reflecting the axial coordinate if necessary, write its endpoints $0<v<t<W$. Its height lies outside $[u_-(0),u_+(0)]$. If $r>u_+(0)>\sqrt{2n}$, set $w_0=u_+^2-2m$; if $r<u_-(0)<\sqrt{2m}$, set $w_0=2m-u_-^2$. Convexity and the chord geometry give $w_0>0$ on $[0,t]$ and $w_0(t)\ge w_0(v)$: in the first case $u_+(v)=r$, $u_+(t)\ge r$, in the second $u_-(v)=r$, $u_-(t)\le r$. By Lem.~\ref{lem:axial-identities} and Prop.~\ref{hyp:F}, $(1-\Lx)w_0\le0$.
Use Duan's polynomial (his equation~(7))
\[
 \phi(x)=x-x^3/12-x^5/480,\qquad (1-\Lx)\phi=x^5/320.
\]
Since $1-W^2/12-W^4/480>0$, we have $\phi>0$ on $(0,W]$. Define the weighted Wronskian
\[
 \mathcal W=e^{-x^2/4}(\phi w_0'-w_0\phi'),\qquad
 \mathcal W(0)=-w_0(0)<0,\quad \mathcal W'<0,
\]
where the derivative sign follows from $(1-\Lx)w_0\le0<(1-\Lx)\phi$ on the interval. Hence
\[
 (w_0/\phi)'=e^{x^2/4}\mathcal W/\phi^2<0,
 \qquad w_0(t)\ge w_0(v)>0\ \Longrightarrow\ \phi(t)>\phi(v).
\]
At an axial endpoint use continuity. Dividing by $t-v$ gives
\[
 0<\frac{\phi(t)-\phi(v)}{t-v}\le1-\frac{t^2+tv+v^2}{12}
 \ \Longrightarrow\ 3H^2+\Omega^2<12,
\]
using $t=H+\Omega$, $v=H-\Omega$. In particular $H<2$.
The convex function on the left of \eqref{eq:loss} is maximized on a vertex of $0\le\Omega\le W/2$, $0\le H\le2$, $\Omega+H\le W$. Direct evaluation at $(0,0),(W/2,0),(W/2,W/2),(W-2,2),(0,2)$ gives the stated bound.
\end{proof}

\begin{proposition}[Uniform linear reflection]\label{prop:linear}
The radial graphs satisfy $f\equiv g$ in every integer dimension $n\ge2$.
\end{proposition}
\begin{proof}
Suppose $q>0$ somewhere. At a positive interior maximum of $q/r$,
\[
 q'=q/r,\qquad q''\le0,\qquad B=D\Pi,\quad \delta>0.
\]
Lem.~\ref{lem:qeq} implies
\begin{equation}\label{eq:maximum}
 0\ge\mathcal M:=1/2+2B^2+\Omega B+(D/r)E.
\end{equation}
If $D\le0$, then $DE\ge0$ and
\[
 \mathcal M\ge\tfrac12+2(B+\Omega/4)^2-\Omega^2/8>0,
\]
a contradiction. For $D>0$, use the scalar $s=Dr=m-r^2/2$ (not arclength) and $e=D\delta$. At the maximum,
\[
 q'=-Dq/a-\eta=q/r\ \Longrightarrow\ H=-\eta=2e+q/r>0.
\]
Thus, with $\lambda=s/(s+a)$,
\[
 2e=\lambda H,\qquad q/r=(1-\lambda)H.
\]
For $0<q<\pi$, put $G(q)=(1-q^2/3)\sin q-q\cos q$. Then
\[
 G(0)=0,\quad G'(q)=\tfrac q3(\sin q-q\cos q)>0
 \ \Longrightarrow\ q\cot q\le1-q^2/3,
 \quad E\ge-q\delta+q^2/3.
\]
If $B\ge0$, even the weaker estimate $E\ge-q\delta$ yields
\[
 \mathcal M\ge\tfrac12-e(q/r)\ge\tfrac12-H^2/8>0.
\]

For $B<0$, put $h=-B>0$ and $\mathfrak L=\lambda(1-\lambda)(1-2a/3)=\lambda(1-\lambda)-(2s/3)(1-\lambda)^2$. Then
\[
 \mathcal M\ge1/2-(\Omega h-2h^2+H^2\mathfrak L/2).
\]
\emph{Case $s\ge1$.} The identity
\[
 (s+a)^2-6sa(1-2a/3)=(s-2a)^2+a^2+4(s-1)a^2>0
 \quad\Longrightarrow\quad \mathfrak L<1/6
\]
and $\Omega h-2h^2\le\Omega^2/8$ give
\[
 \mathcal M\ge\tfrac12-\Omega^2/8-H^2/12>0
\]
by \eqref{eq:loss}, contradicting \eqref{eq:maximum}.

\emph{Case $0<s\le1$.} Here $g=\Omega+H>0$ and $g'=\Pi-\delta<0$. By strict convexity the point $(-g(r),r)$ is on the upper axial graph: the left radial arc has increasing radial height with increasing $x$ precisely where $g'<0$. Locally $u_+'(-g)=-1/g'$. The upper-graph comparison gives
\[
 F_+(-g)=r^2-gr/g'>2n=r^2+2(s+1),\qquad h+e=-Dg'<\frac{s}{2(s+1)}(\Omega+H).
\]
Set $c=s/(s+1)\le1/2$. As $a\le1$, $\lambda\ge c$, and $2h<c\Omega-(\lambda-c)H$. Thus $\Omega/2-2h\ge(\lambda-c)H\ge0$ and
\[
 \Omega h-2h^2\le\Omega^2/8-H^2(\lambda-c)^2/2.
\]
Completing the square in $\lambda$ gives
\[
 \mathfrak L-(\lambda-c)^2\le\frac{3s+1}{8(s+1)^2}<1/6,
\]
since the difference from $1/6$ is $(4s^2-s+1)/(24(s+1)^2)>0$. The total loss is again bounded by \eqref{eq:loss}, contradicting \eqref{eq:maximum}. Interchanging $f,g$ excludes $q<0$; hence $q\equiv0$ and the first-order equation yields $f=g$.
\end{proof}

\subsection{Proofs of the geometric classification}\label{sec:uniqueness}

\begin{proof}[Proof of Thm.~\ref{main:gap}]
Lem.~\ref{lem:H} gives the protected mean-curvature level, and Prop.~\ref{prop:quant-gap} gives the quantitative degree-zero Neumann inequality. The angular bounds are proved in
Sec.~\ref{sec:angular}.
\end{proof}

\begin{proof}[Proof of Thm.~\ref{main:profile}]
By Prop.~\ref{prop:geometry} and ODE uniqueness,
\[
 \cS_n\longleftrightarrow\{R>\sqrt{2n}:g(R)=0\}.
\]
Props.~\ref{prop:domain} and \ref{prop:existence} give a zero on the connected interval $(\sqrt{2n},\infty)\subset\cU$; Thm.~\ref{main:gap} and Prop.~\ref{prop:crossing} give
\[
 g(R)=0\ \Longrightarrow\ \mu^{(3)}_{0,N}<0\ \Longrightarrow\ g'(R)<0
 \ \Longrightarrow\ \#\cS_n=1.
\]
The final implication uses the connected-interval crossing criterion of Prop.~\ref{prop:crossing}. Joint analyticity of the angle system on $r,k>0$ and $\partial_Rg(n,R(n))\ne0$ give local analytic $R(n)$ by the analytic implicit function theorem. The angle system extends analytically to an open neighborhood of $n=2$, since the profile there has strictly positive $r$ and $k$ on the compact angle interval. This proves local analytic continuation across the endpoint, not global uniqueness for $n<2$. Uniqueness glues the branches for $n\ge2$; analytic ODE dependence gives the profile.
\end{proof}

\begin{proof}[Proof of Thm.~\ref{main:geometry}]
Lem.~\ref{lem:normal} $\Rightarrow$ centered axis; Prop.~\ref{prop:G-from-F} $\Rightarrow$ strict convexity and radial graphicality; Prop.~\ref{prop:linear} $\Rightarrow$ reflection symmetry.
\end{proof}

\begin{proof}[Proof of Thm.~\ref{main:rotational}]
Up to orthogonal transformations, Thm.~\ref{main:geometry} and Prop.~\ref{prop:into-S} give $\Sigma\in\cS_n$. Since $\#\cS_n=1$ (Thm.~\ref{main:profile}) and $\Sigma_A^n\in\cS_n$, the claim follows.
\end{proof}

\begin{proof}[Proof of Cor.~\ref{main:shooting}]
Every zero in $\cU$ closes to a profile in $\cS_n$ by Sec.~\ref{sec:setting}, and Thm.~\ref{main:profile} gives existence and uniqueness. For integer $n$, Thm.~\ref{main:rotational} identifies the profile with Angenent's torus, so the zero is its top radius.
\end{proof}

\begin{proof}[Proof of Cor.~\ref{main:classification}]
By \cite[Theorem~2]{KM}, a complete embedded self-shrinking hypersurface of revolution in $\R^{n+1}$ is a
hyperplane, the round cylinder of radius $\sqrt{2(n-1)}$, the round sphere of radius $\sqrt{2n}$, or a smooth
embedded $S^1\times S^{n-1}$. In the last case it is compact, and Thm.~\ref{main:rotational} applies.
\end{proof}

\subsection*{Further questions}
Open questions include sharper flux constants, the extension of the theory to $1<n<2$, and a computer-free determination of the sign of $\Lambda_1-2(n+2)$; see \cite{MI} for its computer-assisted determination. Lem.~\ref{lem:residual} gives a comparison identity for such problems.

\appendix

\section{Degree-zero identities and shooting crossings}\label{app:F1}
Throughout, $R\in\cU$ and $g(R)=0$, and $[0,b]$ is the half-profile from $(0,R)$ to $(0,l)$ in arclength. So
$\kappa=-k<0$ on $[0,b]$, $\theta$ decreases from $0$ to $-\pi$, $x>0$ on $(0,b)$ and $x(0)=x(b)=0$. The closed
profile is the union of the half-profile and its reflection, and it is symmetric, convex and simple
(Sec.~\ref{sec:setting}).

\begin{lemma}[Mean-curvature eigenfunction]\label{lem:H}
The mean curvature $H=\frac12(r\cos\theta-x\sin\theta)$ satisfies $L_0H=H$ and $H'(0)=H'(b)=0$, and it has
exactly one zero in $(0,b)$. Hence $\mu^{(1)}_{0,N}>1=\mu^{(2)}_{0,N}$.
\end{lemma}

\begin{proof}
For real $m$, scale the profile by $p_\lambda=\lambda p$. Its weighted geodesic defect is
$(\lambda-\lambda^{-1})H$ by the profile equation. Differentiation at $\lambda=1$ gives $2H$,
while the normal speed is $2H$, so \eqref{eq:normal-linearization} yields $L_0H=H$.
Writing $\Delta=x\cos\theta+r\sin\theta$, differentiation of $H=\langle p,N\rangle/2$ gives $H'=-\kappa\Delta/2$.
Thus $H'=k\Delta/2$ vanishes at both tips. At every interior zero of $2H=r\cos t+x\sin t$ we have $\cos t<0$, hence $\Delta=x\cos t-r\sin t<0$ and $H'<0$. Since $H(0)=R/2$ and $H(b)=-l/2$, there is exactly one zero. Sturm oscillation gives the assertion.
\end{proof}

Let $v(\cdot;\mu)$ solve $T_0v=\mu v$ with $v(0)=1$, $v'(0)=0$. Put $F(\mu)=v'(b;\mu)$. Its zeros are the Neumann eigenvalues and are simple. Indeed, for $z=\partial_\mu v$ one has $((vz'-v'z)/w)'=v^2/w$, so at a zero of $F$,
\[
 v(b;\mu)F'(\mu)=w(b)\int_0^b v^2/w\,ds>0.
\]
For $\mu>\max P_0$, $(v'/w)'=(\mu-P_0)v/w$ gives $v>0$ and $v'>0$ for $s>0$ by continuation from $0$. Thus $F$ starts positive for large $\mu$ and changes sign at each eigenvalue as $\mu$ decreases.

\begin{proposition}[Shooting variation]\label{prop:crossing-proof}
Let $v=v(\cdot;0)$. Then
\[
  g'(R)=-\frac{w(0)}{w(b)\,k(\pi)}\,v'(b).
\]
Hence $g'(R)=0$ if and only if $0$ is an eigenvalue of $(0,N)$. Otherwise $g'(R)<0$ if and only if the number
of positive eigenvalues of $(0,N)$ is even; in particular $g'(R)<0$ if $\mu^{(3)}_{0,N}<0$. If
$I\subseteq\cU$ is an interval and $\mu^{(3)}_{0,N}<0$ at every zero of $g$ in $I$, then $g$ has at most one
zero in $I$. This proves Prop.~\ref{prop:crossing}.
\end{proposition}

\begin{proof}
Let $p(t;R')=(x,r)(t;R')$ be the solutions of the angle system for $R'$ near $R$. In the angle parameter the
unit tangent $T=(\cos t,-\sin t)$ and the unit normal $N=(\sin t,\cos t)$ do not depend on $R'$, and
$p_t=T/k$, $N_t=T$. Put $J=\langle\partial_{R'}p,N\rangle$ at $R'=R$. Since $\partial_{R'}p_t$ is parallel to
$T$, $J_t=\langle\partial_{R'}p,T\rangle$, and in arclength $J'=kJ_t$. At $t=0$, $\partial_{R'}p=(0,1)=N$ and
$T=(1,0)$, so $J(0)=1$, $J'(0)=0$. At $t=\pi$, $T=(-1,0)$, so $J'(b)=-k(\pi)\,\partial_{R'}x(\pi;R)=-k(\pi)g'(R)$.

All curves of the shooting family solve the weighted geodesic equation. By
\eqref{eq:normal-linearization} their normal variation satisfies $L_0J=0$.
Thus $\tilde v=wJ$ solves $T_0\tilde v=0$. Since $\ell'=0$ at $s=0$ and $s=b$, $\tilde v(0)=w(0)$ and
$\tilde v'(0)=0$, so $\tilde v=w(0)v$, and $w(0)v'(b)=\tilde v'(b)=w(b)J'(b)=-w(b)k(\pi)g'(R)$. This is the
formula.

If zero is not an eigenvalue, the preceding sign count gives $\operatorname{sgn}F(0)=(-1)^{N_+}$, where $N_+$ counts positive Neumann eigenvalues. The formula for $g'$ reverses this sign. By Lemma~\ref{lem:H}, $\mu^{(3)}_{0,N}<0$ gives $N_+=2$.

For the last statement: every zero of $g$ in $I$ is then simple with $g'<0$, so the zeros are isolated, hence finitely many in
each compact subinterval of $I$. If
$R_1<R_2$ were consecutive zeros, $g$ would be negative just to the right of $R_1$ and positive just to the
left of $R_2$, so it would have a further zero between them.
\end{proof}

\section*{Statements and Declarations}
\noindent\textbf{Funding.} This study was financed in part by the Coordena\c{c}\~ao de Aperfei\c{c}oamento de Pessoal de N\'ivel Superior -- Brasil (CAPES) -- Finance Code 001, through master's and doctoral scholarships.

\noindent\textbf{Competing interests.} The author declares no relevant financial or non-financial competing interests.

\noindent\textbf{Use of generative AI.} OpenAI and Anthropic language-model and programming-assistance tools aided mathematical exploration, checking and manuscript preparation. The author takes responsibility for all arguments, results and conclusions.

\noindent\textbf{Data and code availability.} All calculations needed for the proofs are specified in the text. No external data or software are required.

\end{document}